%% file: 0-main.tex
\documentclass{article}
\usepackage[utf8]{inputenc}
\usepackage[T1]{fontenc}
\usepackage{graphicx} 
\usepackage{amsmath}
\usepackage{amsthm}
\usepackage{amssymb}
\usepackage{mathtools}
\mathtoolsset{showonlyrefs}
\usepackage{enumitem}
\usepackage{float}
\usepackage{cancel}
\usepackage{romannum}
\usepackage[
    top=0.75in,
    bottom=0.75in,
    left=0.9in,
    right=0.9in
]{geometry}
\usepackage{setspace} 
\usepackage{empheq}
\usepackage{titlesec, titletoc} 
\usepackage[numbers,sort]{natbib}
\usepackage{url} 
\usepackage[colorlinks,  citecolor=green, linkcolor = black, urlcolor = cyan]{hyperref} 
\usepackage{subcaption}

\theoremstyle{plain}
\newtheorem{theorem}{Theorem}

\newtheorem{lemma}[theorem]{Lemma}

\theoremstyle{definition}

\theoremstyle{remark}
\newtheorem{remark}[theorem]{Remark}

\newcommand{\R}{\mathbb{R}}

\newcommand{\n}{\mathbf{n}}
\newcommand{\T}{\mathbf{T}}
\renewcommand{\c}{\mathbf{c}}
\renewcommand{\u}{\mathbf{u}}

\newcommand{\bfPhi}{\boldsymbol{\Phi}}

\newcommand{\bfkappa}{\boldsymbol{\kappa}}
\newcommand{\bfxi}{\boldsymbol{\xi}}

\newcommand{\eps}{\varepsilon}
\newcommand{\bfalpha}{\boldsymbol{\alpha}}
\newcommand{\bfgamma}{\boldsymbol{\gamma}}

\DeclareMathOperator*{\argmin}{arg\,min}

\title{A Phase-Field Method for Surface Grooving\\ in Polycrystalline Thin Films}
\author{Yuchuan Yang\thanks{Department of Mathematics, University of Michigan. email: \texttt{yuchuan@umich.edu}} \and Selim Esedo\={g}lu\thanks{Department of Mathematics, University of Michigan. email: \texttt{esedoglu@umich.edu}}}
\date{December 2026}

\begin{document}

\pagenumbering{arabic}

\maketitle

\begin{abstract}
We propose a new phase-field method for simulating surface grooving in polycrystalline thin films in two and three dimensions. The well known underlying sharp interface model is that of Mullins \cite{mullins_grooving}.
It features solid-solid interfaces that move via motion by mean curvature, as well as solid-vapor interfaces that move via motion by surface diffusion, thus forming a mixed order, vectorial (multiphase) geometric flow.
One of the additional challenges is the presence of triple junctions where two solid-vapor interfaces meet with a solid-solid interface.
Along these free boundaries, certain boundary conditions need to hold: Instantaneous force balance (Herring angle condition), continuity of the chemical potential, and vanishing mass flux into the junction.
We present careful numerical convergence studies that verify the sharp-interface limit of the new phase-field method is indeed the desired multiphase geometric flow.
\end{abstract}

\section{Introduction}
\label{sec:intro}
\input{1-intro}

\section{Background}
\label{sec:background}
\input{2-background}

\section{New phase-field method}
\label{sec:model}
\input{3-model}

\section{Algorithm}
\label{sec:algorithm}
\input{4-algorithm}

\section{Numerical simulations}
\label{sec:numerics}
\input{5-numerics}

\newpage

\section{Extension to $N\geq 3$ phases in 3D}
\label{sec:extension}
\input{6-extension}

\noindent
\textbf{Acknowledgements:} Yuchuan Yang and Selim Esedo\={g}lu were supported by NSF DMS-2410272.

\noindent
\textbf{Disclosure on AI Use:} ChatGPT was used to assist with implementing the code for the algorithm, in conducting an existing literature search, and to convert a hand-drawn sketch into Figure \ref{fig:groove3d}. The authors assume responsibility for all content.

\bibliographystyle{plain}
\bibliography{12-references}

\end{document}

%% file: 1-intro.tex
Evolution of microstructure in polycrystalline materials during manufacturing processes such as annealing (heat treatment) is of great technological significance, and  accordingly has attracted much attention in materials science literature, starting from the fundamental work of Mullins \cite{mullins}.
It has also been the inspiration for a lot of work in mathematics, in terms of modeling, analysis, and computation.
These materials consist of many single crystal pieces called grains stuck together.
The evolution of the network of boundaries between the grains is often described as steepest descent for an energy that penalizes some notion of total surface area of the network, leading to such mathematically intriguing models as multiphase motion by (weighted) mean curvature.

One of the most interesting -- and challenging -- members of this family of problems is the interaction between the free surface of a thin polycrystalline film with the grains (microstructure) that constitute the film; the free surface separates the film (i.e. the solid phase) from a vapor phase above it.
Intense interest in microstructure of thin films stems from multiple important industrial applications, such as metallic interconnects in integrated circuits and magnetic data storage \cite{barmak_long_2013}.
The detailed discussion in \cite{barmak_long_2013} considers surface grooving as one possible partial explanation for the mismatch observed in experimental results on grain statistics in thin films and models that ignore the dynamics of the free surface.

A model for surface grooving was proposed already by Mullins \cite{mullins_grooving}. 
As in models of pure grain growth \cite{mullins}, the evolution of the network of boundaries is once again given by a geometric motion.
What makes the model for surface grooving especially interesting is its mixed order nature:
The film-vapor (i.e. the solid-vapor) interface evolves via motion by surface diffusion, a fourth order geometric evolution in which the normal speed $v_{sv}$ is given by the surface Laplacian $\Delta_{\Gamma_{sv}}$ of the mean curvature $H_{sv}$ of the interface $\Gamma_{sv}$:
\begin{equation}
\label{eq:mullins1}
v_{sv} = -\Delta_{\Gamma_{sv}} H_{sv}
\end{equation}
up to a mobility factor (a constant).
Solid-solid interfaces $\Gamma_{ss}$ (between neighboring grains), on the other hand, evolve via motion by mean curvature:
\begin{equation}
\label{eq:mullins2}
v_{ss} = H_{ss}
\end{equation}
again up to a mobility factor.
But  perhaps the most challenging aspect of the model are the boundary conditions that need to hold at free boundaries known as triple junctions.
These are formed by the intersection of two solid-vapor interfaces with a solid-solid interface.
Hence, two of the interfaces evolve via a fourth order flow, and the third a second order flow.
In addition to the instantaneous force balance law known as Herring angle condition \cite{herring} familiar from models of pure grain growth \cite{mullins}, there are two additional boundary conditions that need to hold at triple junctions; see Sections \ref{sec:sharp} and \ref{sec:derivation} for a detailed discussion.

Designing numerical methods that can correctly impose these conditions, as well as enable seamless handling of topological changes to the network that are all but inevitable, is a compelling challenge in scientific computing.
Interest in the problem remains high, with much effort focused on phase-field methods.
A particularly relevant recent contribution is \cite{verma2023}.
The authors develop a phase-field method for thermal grooving in polycrystalline films, and present simulations with many grains.
These simulations support some of the effects of thermal grooving on microstructure that was anticipated in \cite{barmak_long_2013}:
Coarsening of the microstructure due to grain growth stagnates, often reaching what appears to be a nontrivial stationary state with many grains.
However, close investigation of the authors' proposed phase-field model reveals that the solid-vapor interface $\Gamma_{sv}$ would be expected to move by a {\em non-local} normal speed of the form
\begin{equation}
\label{eq:nonlocal}
v_{sv} = \big( I - \Delta_{\Gamma_{sv}}^{-1} \big)^{-1} H_{sv}
\end{equation}
instead of the {\em local} evolution law (\ref{eq:mullins1}) prescribed by Mullins' model \cite{mullins_grooving} (even in the limit as a parameter in their method, called the bulk mobility $M_b$, vanishes).
In fact, it was already recognized in \cite{barrett2007} that an interfacial velocity of the form (\ref{eq:nonlocal}) would result from attempting to combine surface diffusion with mean curvature motion by a phase-field method in the manner of \cite{verma2023}.
There, the authors are able to obtain the local evolution law (\ref{eq:mullins1}) for the solid-vapor interface with their phase-field system, but at the expense of rendering the dynamics of the solid-solid interfaces {\em quasistatic} in the sharp interface limit, i.e. grain boundaries evolve at a faster time scale (equivalently, they have infinite mobility).
In the interest of fully exploring Mullins' model, the ability to set {\em finite} mobilities in (\ref{eq:mullins1}) and (\ref{eq:mullins2}) is highly desirable.
Another very relevant contribution in this context is \cite{cahnnovickcohen1994, novick_cohen_2000} that develops a phase-field method combining surface diffusion (for interfaces separating a ``disordered'' phase from ordered phases) in a network with mean curvature motion (for interfaces between distinct ``ordered'' phases) in the sharp interface limit; however, this dynamics is obtained only if the curvatures of the interfaces between ordered phases are vanishingly small in the same limit.

In this paper, we propose a new phase-field method for Mullins' model of surface grooving in polycrystalline films, where solid-vapor and solid-solid interfaces evolve at the same time scale according to the {\em local} evolution laws (\ref{eq:mullins1}) and (\ref{eq:mullins2}) respectively (i.e. with finite mobilities that can be specified), together with the aforementioned free boundary conditions at triple junctions (discussed in great detail below).
We carry out careful numerical convergence studies to verify its convergence to the desired sharp-interface evolution.
We also present preliminary simulations in three dimensions with many grains.
As explained in Section \ref{sec:numerics}, the algorithm is sufficiently efficient to enable large scale simulations with many more grains to be of interest to materials scientists, which will be explored elsewhere subsequently.

%% file: 2-background.tex
In this section, we first recall the sharp-interface description of Mullins' model of surface grooving in polycrystalline films from \cite{mullins_grooving}.
We then discuss in the simpler two phase (scalar) setting our numerical treatment of the degenerate mobility Cahn-Hilliard equation in preparation for the (vectorial) coupled multi-phase-field equation proposed subsequently in Section \ref{sec:model}.
\subsection{Sharp-interface model}
\label{sec:sharp}

Let $\Sigma_1,\Sigma_2,\ldots,\Sigma_{N+1}$ denote the partition of a domain $D$ into $N+1$ essentially disjoint sets:
\begin{equation}
\bigcup_{i=1}^{N+1} \Sigma_i = D \mbox{, and } \Big| \Sigma_i \cap \Sigma_j \Big| = 0 \mbox{ for any } i\not=j.
\end{equation}
Here $|S|$ denotes the volume in $\mathbb{R}^3$ or area in $\mathbb{R}^2$ of a set $S$.
The sets $\Sigma_1,\Sigma_2,\ldots,\Sigma_N$ represent space occupied by the $N$ grains that constitute the polycrystalline thin film; the final set $\Sigma_{N+1}$ represents the space occupied by vapor.

Our goal is to develop algorithms in $\mathbb{R}^3$ for arbitrary $N$; our chosen approach of phase field methods allows immediate extension to that level of generality, once it is correctly formulated in the simplified, preliminary context of three phases in $\mathbb{R}^2$.
We will therefore henceforth take $N=2$ and work in the plane.
\begin{figure}[h]
\begin{center}
\includegraphics[scale=0.75]{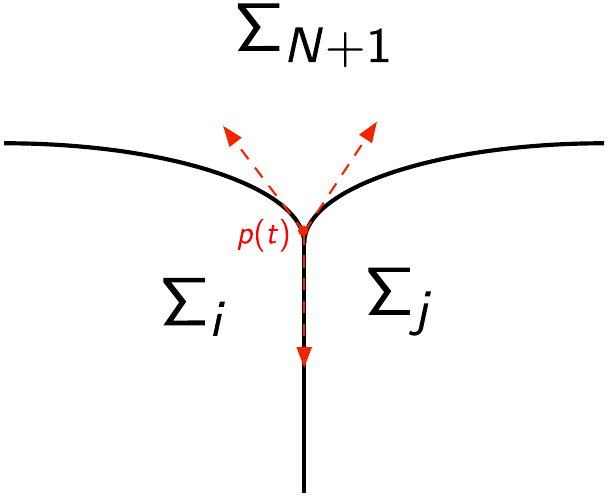}
\caption{\footnotesize $\Sigma_i$ and $\Sigma_j$ represent two grains in the polycrystalline film; $\Sigma_{N+1}$ represents vapor region. $p(t)$ is the location of the triple junction, part of the unknown in the free boundary problem.}
\end{center}
\end{figure}

Let us denote the interface between regions $\Sigma_i$ and $\Sigma_j$ as
\begin{equation}
\Gamma_{i,j} = \left( \partial \Sigma_i \right) \cap \left( \partial \Sigma_j \right).
\end{equation}
For $x\in\Gamma_{i,j}(t)$, let $n_{i,j}(x,t)$ denote the outward unit normal to $\Sigma_i(t)$.
With a slight abuse of notation, we will also let $\Gamma_{i,j}(s,t)$ denote a parametrization by arclength $s$ of $\Gamma_{i,j}(t)$, with $s=0$ coinciding with the triple junction $p(t)$.
Let $\kappa_{i,j}(x,t)$ denote the curvature of $\Gamma_{i,j}$ at a point $x\in\Gamma_{i,j}$.

According to Mullins' model \cite{mullins_grooving}, the three interfaces $\Gamma_{1,3}(t)$, $\Gamma_{2,3}(t)$, and $\Gamma_{1,2}(t)$ in the case $N=2$ obey the following dynamics:
The two solid-vapor interfaces $\Gamma_{1,3}(t)$ and $\Gamma_{2,3}(t)$ evolve by the normal speed
\begin{equation}
\label{eq:kss}
v_{1,3}(x,t) = -\partial_{ss} \kappa_{1,3}(x,t) \mbox{ for } x\in\Gamma_{1,3}(t) \mbox{, and } v_{2,3}(x,t) = - \partial_{ss} \kappa_{2,3}(x,t) \mbox{ for } x\in\Gamma_{2,3}(t)
\end{equation}
which is a high order geometric flow known as {\em motion by surface diffusion}: It is described by a fourth order parabolic partial differential equation (PDE) in terms of the parametrizations $\Gamma_{1,3}(s,t)$ and $\Gamma_{2,3}(s,t)$ of the two curves.

The solid-solid interface $\Gamma_{1,2}(t)$, on the other hand, evolves by {\em motion by curvature}:
\begin{equation}
\label{eq:k}
v_{1,2}(x,t) = \kappa_{1,2}(x,t) \mbox{ for } x\in\Gamma_{1,2}(t)
\end{equation}
which is a second order parabolic PDE in terms of the parametrization $\Gamma_{1,2}(s,t)$ of the interface.
Since at the junction point we have two fourth order PDEs appearing, there need to be further boundary conditions specified than in the multiphase curvature motion case.

Mullins \cite{mullins_grooving} identifies four conditions that need to hold at a triple junction $p(t)$ formed by the intersection of the solid-vapor interfaces $\Gamma_{1,3}$, $\Gamma_{2,3}$ with the solid-solid interface $\Gamma_{1,2}$:
\begin{enumerate}
\item Attachment:
\begin{equation}
\label{eq:attachment}
\Gamma_{1,3}(0,t) = \Gamma_{2,3}(0,t) = \Gamma_{1,2}(0,t) = p(t) \mbox{ for all } t\geq 0.
\end{equation}
\item Instantaneous force balance, i.e. Herring angle condition \cite{herring}:
\begin{equation}
\label{eq:herring}
\sigma_{sv} \partial_s \Gamma_{1,3}(p(t),t) + \sigma_{sv} \partial_s \Gamma_{2,3}(p(t),t) + \sigma_{ss} \partial_s \Gamma_{1,2}(p(t),t) = 0
\end{equation}
where $\sigma_{sv}$ and $\sigma_{ss}$ are the {\em surface tensions} associated with the solid-vapor interfaces $\Gamma_{1,3}$ \& $\Gamma_{2,3}$, and the solid-solid interface $\Gamma_{1,2}$, respectively.
\item Continuity of the chemical potential:
\begin{equation}
\label{eq:potential}
\kappa_{1,3}(p(t),t) = \kappa_{2,3}(p(t),t)
\end{equation}
\item Mass flux into the triple junction vanishes:
\begin{equation}
\label{eq:flux}
\partial_s \kappa_{1,3}(p(t),t) + \partial_s \kappa_{2,3}(p(t),t) = 0
\end{equation}
\end{enumerate}

In modern language, Mullins' model (\ref{eq:kss}) \& (\ref{eq:k}) together with the junction conditions (\ref{eq:attachment})-(\ref{eq:flux}) can be recognized as formal gradient flow for the energy
\begin{equation}
\label{eq:E}
E(\Sigma_1,\Sigma_2,\Sigma_3) = \sigma_{sv} \mbox{Per}(\Sigma_3) + \frac{1}{2} \sigma_{ss} \Big( \mbox{Per}(\Sigma_1) + \mbox{Per}(\Sigma_2) - \mbox{Per}(\Sigma_1 \cup \Sigma_2) \Big) 
\end{equation}
with respect to the $L^2$ inner product in $\Gamma_{1,2}$, and the $H^{-1}$ inner product in $\Gamma_{1,3} \cup \Gamma_{2,3} = \partial\Sigma_3$; see Section \ref{sec:derivation} for a formal derivation.
Here, $\mbox{Per}(\Sigma)$ for a set $\Sigma$ denotes its {\em perimeter}, i.e. the length in $\mathbb{R}^2$ or the area in $\mathbb{R}^3$ of its boundary, defined more precisely as the total variation of its characteristic function.
Our algorithm for simulating this dynamics will be based on a {\em minimizing movements} \cite{degiorgi} approach using a diffuse interface approximation to the sharp interface energy (\ref{eq:E}).
We note that distinct {\em mobilities} can be introduced into (\ref{eq:kss}) and (\ref{eq:k}) for the three interfaces at little cost; for simplicity, we will focus on the case of identical mobilities in what follows.

\subsection{Variational derivation of Mullins' model}
\label{sec:derivation}
In this section, we give a derivation of Mullins' model (\ref{eq:kss}) \& (\ref{eq:k}) along with the junction conditions \eqref{eq:attachment}-\eqref{eq:flux} as formal gradient flow of energy \eqref{eq:E} with respect to the $H^{-1}(\Gamma_{1,3}\cup \Gamma_{2,3})$ inner product in $\Gamma_{1,3}$ and $\Gamma_{2,3}$, and with respect to the $L^2(\Gamma_{1,2})$ inner product in $\Gamma_{1,2}$.

Let $\Gamma_{1,3}^0(s)$, $\Gamma_{2,3}^0(s)$, $\Gamma_{1,2}^0(s)$ denote the arc-length parametrizations of the free surface and the grain boundary respectively, where the respective domains of the arc-length parameter $s$ are $[0,L_{1,3}]$, $[0,L_{2,3}]$, $[0,L_{1,2}]$. Consider perturbations to the curves by
\begin{equation}
    \Gamma_{i,j}(s,t) \coloneqq \Gamma_{i,j}^0(s) + t\bfxi_{i,j}(s),
\end{equation}
where $\bfxi_{i,j}:[0,L_{i,j}] \to \R^2$ satisfy the condition
\begin{equation}
    \bfxi_{1,3}(0) = \bfxi_{2,3}(0) = \bfxi_{1,2}(0),
\end{equation}
meaning that the curves remain attached at the triple junction for all $t$, i.e. \eqref{eq:attachment}. Since we are only interested in deriving the boundary conditions at the triple junction, we may assume for simplicity that the supports of $\bfxi_{i,j}$ exclude $s=L_{i,j}$ so that no boundary terms at $s=L_{i,j}$ enter our calculations. Let $v_{i,j} = \bfxi_{i,j}\cdot\n_{i,j}$ denote the normal velocities. We also assume that the normal velocities along the free surface have mean zero, i.e. 
\begin{equation}
    \int_0^{L_{1,3}} v_{1,3}\;ds +  \int_0^{L_{2,3}} v_{2,3}\;ds = 0.
\end{equation}

The $L^2$ inner product of \emph{normal velocities} $v_{1,2}$ and $w_{1,2}$ along the grain boundary $\Gamma_{1,2}^0$ is defined by
\begin{equation}
    \langle v_{1,2},w_{1,2} \rangle_{L^2(\Gamma_{1,2}^0)} \coloneqq \int_0^{L_{1,2}}v_{1,2}(s)w_{1,2}(s)\;ds.
\end{equation}
The $H^{-1}$ inner product of \emph{normal velocities} $(v_{1,3},v_{2,3})$ and $(w_{1,3},w_{2,3})$ along the \emph{combined} free surface $\Gamma_{v}^0 \coloneqq \Gamma_{1,3}^0\cup\Gamma_{2,3}^0$ is defined by
\begin{equation}\label{eq:H-1gamma}
\begin{split}
    \langle (v_{1,3},v_{2,3}),(w_{1,3},w_{2,3}) \rangle_{H^{-1}(\Gamma_{v}^0)} &\coloneqq \int_0^{L_{1,3}} v_{1,3}(-\partial_{ss})^{-1}w_{1,3}\;ds + \int_0^{L_{2,3}} v_{2,3}(-\partial_{ss})^{-1}w_{2,3}\;ds \\
    &= \int_0^{L_{1,3}} w_{1,3}(-\partial_{ss})^{-1}v_{1,3}\;ds + \int_0^{L_{2,3}} w_{2,3}(-\partial_{ss})^{-1}v_{2,3}\;ds
\end{split}
\end{equation}
where $(v_{1,3},v_{2,3})$ and $(w_{1,3},w_{2,3})$ must satisfy the combined mean zero conditions
\begin{equation}
\begin{split}
    \int_0^{L_{1,3}} v_{1,3}\;ds + \int_0^{L_{2,3}} v_{2,3}\;ds &= 0\\
    \int_0^{L_{1,3}} w_{1,3}\;ds + \int_0^{L_{2,3}} w_{2,3}\;ds &= 0.
\end{split}
\end{equation}
The functions $\phi_{i,j} = (-\partial_{ss})^{-1}v_{i,j}$ are obtained by solving
\begin{equation}\label{eq:phi}
    \begin{cases}
        -\partial_{ss}\phi_{1,3} = v_{1,3}\\ 
        -\partial_{ss}\phi_{2,3} = v_{2,3}\\
        \phi_{1,3}(0) = \phi_{2,3}(0)\\
        \partial_s \phi_{1,3} (0) + \partial_s \phi_{2,3}(0) = 0\\
        \partial_s \phi_{1,3} (L_{1,3}) = \partial_s \phi_{2,3}(L_{2,3}) = 0\\
        \int_0^{L_{1,3}} \phi_{1,3}(s)\;ds + \int_0^{L_{2,3}} \phi_{2,3}(s)\;ds = 0
    \end{cases}
\end{equation}
(and similarly for $\varphi_{i,j} = (-\partial_{ss})^{-1}w_{i,j}$). Viewing $\Gamma_{v}^0 = \Gamma_{1,3}^0\cup\Gamma_{2,3}^0$ as a contiguous free surface and concatenating the normal velocities (with the correct orientation) via
\begin{equation*}
    v(s) = \begin{cases}
        v_{1,3}(-s), & s\in [-L_{1,3},0)\\
        v_{2,3}(s), & s\in [0,L_{2,3})
    \end{cases}
\end{equation*}
\begin{equation*}
    w(s) = \begin{cases}
        w_{1,3}(-s), & s\in [-L_{1,3},0)\\
        w_{2,3}(s), & s\in [0,L_{2,3}),
    \end{cases}
\end{equation*}
the $H^{-1}$ inner product \eqref{eq:H-1gamma} can also be written as
\begin{equation}
    \langle v,w\rangle_{H^{-1}(\Gamma_v^0)} = \int_{-L_{1,3}}^{L_{2,3}} v(-\partial_{ss})^{-1}w\;ds = \int_{-L_{1,3}}^{L_{2,3}} w(-\partial_{ss})^{-1}v\;ds,
\end{equation}
where $\phi = (-\partial_{ss})^{-1}v$ solves
\begin{equation}
    \begin{cases}
        -\partial_{ss}\phi = v\\
        \partial_s \phi(-L_{1,3}) = \partial_s \phi(L_{2,3}) = 0\\
        \int_{-L_{1,3}}^{L_{2,3}}\phi(s)\;ds = 0.
    \end{cases}
\end{equation}

Rewriting energy \eqref{eq:E} in terms of the parametrizations $\Gamma_{i,j}$ and computing the first variation using integration by parts:
\begin{equation}
    \begin{split}
        &\dfrac{d}{dt}\bigg\lvert_{t=0}\bigg\{\sigma_{sv}\int_0^{L_{1,3}}|\partial_s \Gamma_{1,3}(s,t)|\;ds + \sigma_{sv}\int_0^{L_{2,3}}|\partial_s \Gamma_{2,3}(s,t)|\;ds + \sigma_{ss}\int_0^{L_{1,2}}|\partial_s \Gamma_{1,2}(s,t)|\;ds\bigg\}\\
        &= \sigma_{sv}\int_0^{L_{1,3}}(-\bfkappa_{1,3}^0)\cdot\bfxi_{1,3}\;ds + \sigma_{sv}\int_0^{L_{2,3}}(-\bfkappa_{2,3}^0)\cdot\bfxi_{2,3}\;ds + \sigma_{ss}\int_0^{L_{1,2}}(-\bfkappa_{1,2}^0)\cdot\bfxi_{1,2}\;ds\\
        &\qquad - \left( \sigma_{sv}\partial_s \Gamma_{1,3}^0 + \sigma_{sv}\partial_s \Gamma_{2,3}^0 + \sigma_{ss}\partial_s \Gamma_{1,2}^0 \right)\cdot\bfxi_{1,3}\big|_{s=0}.
    \end{split}
\end{equation}
Write $(-\bfkappa_{i,j}^0)\cdot\bfxi_{i,j} = (-\kappa_{i,j}^0) v_{i,j}$, and let $\phi_{i,j} = (-\partial_{ss})^{-1}v_{i,j}$ for $(i,j) = (1,3),(2,3)$, as in \eqref{eq:phi}. Integrating by parts again (this time along $\Gamma_{1,3}$ and $\Gamma_{2,3}$ only) and reminding ourselves that no boundary terms at $s=L_{i,j}$ show up, the expression above is equal to
\begin{equation}
    \begin{split}
        &\sigma_{sv}\int_0^{L_{1,3}}(-\partial_s \kappa_{1,3}^0)\partial_s\phi_{1,3}\; ds + \sigma_{sv}\int_0^{L_{2,3}}(-\partial_s \kappa_{2,3}^0)\partial_s\phi_{2,3}\; ds + \sigma_{ss}\int_0^{L_{1,2}}(-\kappa_{1,2}^0)v_{1,2}\;ds\\
        &\qquad + \sigma_{sv}(\kappa_{2,3}^0 - \kappa_{1,3}^0)\partial_s\phi_{1,3}\big|_{s=0}\\
        &\qquad - \left( \sigma_{sv}\partial_s \Gamma_{1,3}^0 + \sigma_{sv}\partial_s \Gamma_{2,3}^0 + \sigma_{ss}\partial_s \Gamma_{1,2}^0 \right)\cdot\bfxi_{1,3}\big|_{s=0},
    \end{split}
\end{equation}
where we have used $\partial_s \phi_{1,3} (0) + \partial_s \phi_{2,3}(0) = 0$ from \eqref{eq:phi}. Integrating by parts one last time, this becomes
\begin{equation}\label{eq:firstvariation}
    \begin{split}
        &\sigma_{sv}\int_0^{L_{1,3}}\partial_{ss} \kappa_{1,3}^0 \phi_{1,3}\; ds + \sigma_{sv}\int_0^{L_{2,3}}\partial_{ss} \kappa_{2,3}^0 \phi_{2,3}\; ds + \sigma_{ss}\int_0^{L_{1,2}}(-\kappa_{1,2}^0)v_{1,2}\;ds\\
        &\qquad + \sigma_{sv}(\partial_s \kappa_{1,3}^0 + \partial_s \kappa_{2,3}^0)\phi_{1,3}\big|_{s=0}\\
        &\qquad + \sigma_{sv}(\kappa_{2,3}^0 - \kappa_{1,3}^0)\partial_s\phi_{1,3}\big|_{s=0}\\
        &\qquad - \left( \sigma_{sv}\partial_s \Gamma_{1,3}^0 + \sigma_{sv}\partial_s \Gamma_{2,3}^0 + \sigma_{ss}\partial_s \Gamma_{1,2}^0 \right)\cdot\bfxi_{1,3}\big|_{s=0}\\
        =\;&\langle(\sigma_{sv}\partial_{ss} \kappa_{1,3}^0 , \sigma_{sv}\partial_{ss} \kappa_{2,3}^0) , (v_{1,3},v_{2,3})\rangle_{H^{-1}(\Gamma_v^0)} + \langle -\sigma_{ss}\kappa_{1,2}^0 ,v_{1,2}\rangle_{L^2(\Gamma_{1,2}^0)}\\
        &\qquad + \sigma_{sv}(\partial_s \kappa_{1,3}^0 + \partial_s \kappa_{2,3}^0)\phi_{1,3}\big|_{s=0}\\
        &\qquad + \sigma_{sv}(\kappa_{2,3}^0 - \kappa_{1,3}^0)\partial_s\phi_{1,3}\big|_{s=0}\\
        &\qquad - \left( \sigma_{sv}\partial_s \Gamma_{1,3}^0 + \sigma_{sv}\partial_s \Gamma_{2,3}^0 + \sigma_{ss}\partial_s \Gamma_{1,2}^0 \right)\cdot\bfxi_{1,3}\big|_{s=0},
    \end{split}
\end{equation}
where we have used $\phi_{1,3}(0) = \phi_{2,3}(0)$ from \eqref{eq:phi}. 
Admissible perturbations $\{\bfxi_{i,j}\}$ can be chosen to concentrate at the junction $s=0$ so that any one of the boundary terms in (\ref{eq:firstvariation}) is all that survives, implying that {\em each} boundary condition \eqref{eq:herring}-\eqref{eq:flux} must hold at equilibrium.
Moreover, by the same token, violation of {\em any} of the three boundary conditions \eqref{eq:herring}-\eqref{eq:flux} at any time $t>0$ implies existence of an admissible perturbation $\{\bfxi_{i,j}\}$ with $\lVert (v_{1,3},v_{2,3}) \rVert_{H^{-1}({\Gamma_v^0})}$, $\lVert v_{1,2}\rVert_{L^2(\Gamma_{1,2}^0)} \leq 1$ concentrated near $s=0$ so that \eqref{eq:firstvariation} is arbitrarily negative, meaning energy can be dissipated at an arbitrarily high rate with a perturbation that is arbitrarily small in the $H^{-1}(\Gamma_v^0)$ and $L^2(\Gamma_{1,2}^0)$ norms.
We thus conclude that boundary conditions \eqref{eq:herring}-\eqref{eq:flux} must hold not only at equilibrium, but at all times $t>0$ of the evolution.
The integral terms in (\ref{eq:firstvariation}) then identify (\ref{eq:kss}) \& (\ref{eq:k}) as the gradient descent evolution law along the interfaces.

\subsection{Approximation of perimeter}
A fundamental component of phase-field methods for interfacial motions in the presence of surface tension is the diffuse interface approximation of the perimeter of a set.
Extending our focus from sets to functions $u\in L^1(\Omega)$, $\Omega\subset\R^d$, define
\begin{equation}
\label{eq:Pe}
P(u) =
\begin{cases}
\mbox{Per}_\Omega\left( \{ x\in\Omega \, : \, u(x)=1 \}\right) & \text{ if } u(x) \in \{0,1\} \text{ a.e. },\\
+\infty & \text{otherwise}.
\end{cases}
\end{equation}
The classic work \cite{modica_mortola} of Modica \& Mortola establishes the convergence
\begin{equation}
\label{eq:mm}
\int_\Omega \frac{\eps}{2} |\nabla u|^2 + \frac{1}{\eps} W(u) \,dx \to \sigma P(u)
\end{equation}
as $\eps \to 0^+$ in the sense of Gamma convergence \cite{dalmaso_book}.
Here, $W:\mathbb{R} \to \mathbb{R}$ is a double well potential of depth zero wells at $0$ and $1$; a typical example is $W(\xi) = \xi^2 (1-\xi)^2$.
The constant $\sigma$, namely the {\em surface tension}, is given in terms of the solution of a one dimensional optimization problem, defined completely in terms of the potential $W$ (see discussion in Section \ref{subseq:mobility}).
There are various extensions of (\ref{eq:mm}) to multiple phases.

We will use a variant of Baldo's \cite{baldo} extension to multiple phases of Modica \& Mortola's approximation (\ref{eq:mm}):
\begin{equation}
\label{eq:Ee}
E_\eps (u,v) = \int_\Omega \frac{\eps}{2} \Big( |\nabla u|^2 + |\nabla v|^2 \Big) + \frac{1}{\eps} W(u,v) \, dx
\end{equation}
where $(u,v) \, : \, \Omega \to \mathbb{R}^2$ is the vectorial order parameter, and $W \, : \, \mathbb{R}^2 \to \mathbb{R}$ is a triple-well potential with equal depth wells.
Convergence of (\ref{eq:Ee}) to (\ref{eq:E}) in the precise sense of $\Gamma$-convergence is one of the fundamental results in \cite{baldo}.
As in the scalar (two-phase) case, the resulting surface tension associated with the interfaces is given as the solution of a one dimensional (vectorial) optimization problem that only depends on the choice of potential $W$.

\subsection{Cahn-Hilliard equation with degenerate mobility}
We take the time to discuss $H^{-1}$ gradient descent on the approximation (\ref{eq:mm}) in the simpler two phase setting, as it will constitute one of the more computationally involved components of the multiphase method described in Section \ref{sec:model} below.

As noted earlier, motion by surface diffusion arises as formal gradient flow for perimeter with respect to the $H^{-1}$ inner product on normal vector fields (with vanishing mean) that live on the (evolving) interface; the integration is with respect to length (in $\mathbb{R}^2$) or area (in $\mathbb{R}^3$) element on the interface.
The Cahn-Hilliard equation with {\em degenerate mobility} is one of the best known diffuse interface methods for approximating this high order geometric motion.
In the two-phase setting,
\begin{equation}
\label{eq:ch}
v_t = - \nabla \cdot \left( \mu(v) \nabla \Big( \Delta v - \frac{1}{\varepsilon^2} W'(v) \Big) \right)
\end{equation}
where $\mu \, : \, \mathbb{R} \to \mathbb{R}$ can be taken to be e.g. $\mu(\xi) = \xi^2 (1-\xi)^2$, but for well-posedness a regularization parameter $\delta>0$ is required; a typical choice of $\mu(\xi)$ is then $\mu_\delta(\xi) = \xi^2 (1-\xi)^2 + \delta$.
The convergence of (\ref{eq:ch}) to the desired sharp interface dynamics of surface diffusion has been the focus of intense mathematical research, and has been verified at the level of formal asymptotics in e.g. \cite{cahn_elliott_novick_cohen, lee_munch_suli}.
There are subtleties involved, such as the precise form the mobility function $\mu$ and the potential $W$ have to take, in order for this limit to hold; see e.g. \cite{dai_du}.

It was already noted in \cite{cahn_taylor,taylor_cahn} that the relation between the diffuse interface formulation (\ref{eq:ch}) and motion by surface diffusion can be understood from a variational perspective, via minimizing movements.
The optimization problem
\begin{equation}
\label{eq:chmm}
\min_v \int_\Omega \frac{\eps}{2} |\nabla v|^2 + \frac{1}{\eps} W(v) \, dx + \frac{\eps}{2\delta t} \int_\Omega (v-v_n) \mathcal{L}^{-1}_n (v-v_n) \, dx  
\end{equation}
where the differential operator $\mathcal{L}_n$ at every time step $n$ is defined by
\begin{equation}
\label{eq:L}
\mathcal{L}_n\phi = -\nabla \cdot \big( \mu(v_n) \nabla \phi \big)
\end{equation}
has as its minimizer the function $v_{n+1}$ that satisfies the Euler-Lagrange equation
\begin{equation}
\frac{v_{n+1}-v_n}{\delta t} = - \nabla \cdot \left( \mu(v_n) \nabla \Big( \Delta v_{n+1} - \frac{1}{\eps^2} W'(v_{n+1}) \Big) \right) 
\end{equation}
which is easily recognized as a semi-implicit time discretization of equation (\ref{eq:ch}).
The movement limiter (or proximal) term
\begin{equation}\label{eq:proxy}
\int_\Omega (v_{n+1}-v_n) \mathcal{L}_n^{-1} (v_{n+1}-v_n) \, dx
\end{equation}
that appears in the minimizing movements formulation (\ref{eq:chmm}) can be understood as a proxy for $\| \phi \|^2_{H^{-1}(\Gamma_n)}$ where
$\phi$ is the normal component of the vector field that perturbs $\Gamma_n$ to $\Gamma_{n+1}$.
Indeed,
\begin{equation}
\mathcal{L}^{-1}_n \phi = \argmin_\psi \; \frac{1}{2} \int_\Omega \mu(v_n(x))|\nabla \psi|^2 \,  \, dx - \int_\Omega \psi \phi \, dx 
\end{equation}
and $\mu(v_n(x)) \, dx$ acts as a delta function concentrating along the interface $\Gamma_n$.
This suggests the saddle point formulation:
\begin{equation}
\min_{\substack{v\\ \int v \, dx = \int v_n \, dx}} \;  \max_\psi
\int_\Omega \frac{\varepsilon}{2}  |\nabla v|^2 + \frac{1}{\varepsilon} W(v) - \frac{\eps}{\delta t} \left\{ \frac{1}{2} \mu(v_n(x)) |\nabla \psi|^2 - (v-v_n)\psi \right\} \, dx.
\end{equation}
A simple but natural algorithm for its solution is alternating $L^2$ gradient ascent and descent steps on the two variables $\psi$ and $v$, respectively, with the update on $v$ followed by a projection onto the constraint set.
See Section \ref{sec:algorithm} for details of the iteration.

\subsection{Surface tension and mobility coefficients}\label{subseq:mobility}

We now briefly discuss how the surface tension and mobility coefficients induced by the degenerate mobility Cahn-Hilliard equation \eqref{eq:ch} can be calculated (and thus modified accordingly). The formal sharp-interface limit of \eqref{eq:ch} is motion by surface diffusion:
\begin{equation}
    \underbrace{V_\perp}_{\text{normal velocity}} = -m\sigma \partial_{ss}\kappa,
\end{equation}
where $m$, $\sigma$ refer to the induced mobility and surface tension coefficients respectively and it is known that $m\sigma = \frac{1}{36}$ for the particular choice of $\mu(\xi) = W(\xi) = \xi^2(1-\xi)^2$. We would like to elucidate how these constants naturally show up from the variational (gradient flow) perspective. From the Gamma convergence results for the diffuse approximation of perimeter $\int_\Omega \frac{\eps}{2}|\nabla v|^2 + \frac{1}{\eps}W(v)\;dx$, it is well-known that the induced surface tension coefficient is
\begin{equation}
    \sigma = \int_\R \dfrac{1}{2}(q'(s))^2  + W(q(s))\;ds = \int_0^1 \sqrt{2W(s)}\;ds = \dfrac{\sqrt{2}}{6},
\end{equation}
where 
\begin{equation}
    q(s) = \dfrac{1}{1+e^{-\sqrt{2}s}}
\end{equation}
is the optimal profile which satisfies the ODE $q' = \sqrt{2}q(1-q)$. The mobility constant $m=\frac{1}{6\sqrt{2}}$, on the other hand, arises from the weighted $H^{-1}$ metric: 
\begin{equation}\label{eq:H-1norm}
    \lVert f \rVert_{H_{\mu(v)/\eps}^{-1}}^2 = \max_{\psi} \left\{ \int_\Omega 2f\psi - \dfrac{\mu(v)}{\eps}\lvert\nabla\psi\rvert^2\;dx \right\}
\end{equation}
defined for $f:\Omega \to \R$ with $\int_\Omega f(x)\;dx = 0$ (cf. \eqref{eq:chmm}-\eqref{eq:L}). To see this, suppose $v(x,t)$ is a solution to the degenerate mobility Cahn-Hilliard equation and approximates the evolution of a simple, smooth, closed curve $\Gamma = \Gamma(t)$ by surface diffusion. Near the curve, assume an ansatz 
\begin{equation}\label{eq:ansatz}
    v(x,t) \approx q\left( \dfrac{d_{\Gamma}(x)}{\eps} \right) \implies v_t(x,t) \approx -\dfrac{V_\perp}{\eps}q'\left( \dfrac{d_{\Gamma}(x)}{\eps} \right)
\end{equation}
where $d_{\Gamma}$ is the signed distance function to the curve $\Gamma$. Let $\phi(s)$ be a test function along $\Gamma$, and extend it to $\psi$ defined on all of $\Omega$ so that it is constant in the normal direction to $\Gamma$ (in a tubular neighborhood):
\begin{equation}
    \psi(s,z) = \phi(s), \qquad \forall z\in(-\delta,\delta), \qquad \eps \ll \delta \ll 1
\end{equation}
where $z$ denotes the signed distance from $\Gamma$ along the normal, i.e. $z = d_\Gamma$ (cf. \cite{RSK}). Then, using $v_t$ for $f$ in the functional of \eqref{eq:H-1norm} and plugging in the ansatz \eqref{eq:ansatz}, we get
\begin{equation}
\begin{split}
    &\int_\Omega 2v_t \psi - \dfrac{\mu(v)}{\eps}|\nabla \psi|^2\;dx\\
    &\approx 2\int_{-\delta}^\delta \dfrac{1}{\eps}q'\left( \dfrac{z}{\eps} \right)\;dz \int_\Gamma V_\perp\phi\;ds - \int_{-\delta}^\delta \dfrac{\mu\left( q(z/\eps) \right)}{\eps}\;dz \int_\Gamma |\phi_s|^2\;ds.
\end{split}
\end{equation}
Note that we have absorbed the negative sign coming from \eqref{eq:ansatz} into $\phi$, since we will be optimizing over $\phi$ anyway. As $q(s)$ is the optimal profile going from 0 to 1, and $\eps\ll\delta$, we see that 
\begin{equation}
    \int_{-\delta}^\delta \dfrac{1}{\eps}q'\left( \dfrac{z}{\eps} \right)\;dz \approx 1.
\end{equation}
On the other hand,
\begin{equation}
    \int_{-\delta}^\delta \dfrac{\mu\left( q(z/\eps) \right)}{\eps}\;dz \approx \int_\R \mu(q(z))\;dz = \int_0^1 \dfrac{\mu(\xi)}{\sqrt{2}\xi(1-\xi)}\;d\xi = \dfrac{1}{\sqrt{2}}\int_0^1\xi(1-\xi)\;d\xi = \dfrac{1}{6\sqrt{2}} = m,
\end{equation}
where we have used a substitution $\xi = q(z)$ together with the ODE $q' = \sqrt{2}q(1-q)$. Thus,
\begin{equation}
     \int_\Omega 2v_t \psi - \dfrac{\mu(v)}{\eps}|\nabla \psi|^2\;dx \approx \int_\Gamma 2V_\perp\phi - \dfrac{1}{6\sqrt{2}}|\phi_s|^2\;ds = \dfrac{1}{6\sqrt{2}} \int_\Gamma 2(6\sqrt{2})V_\perp\phi - |\phi_s|^2\;ds.
\end{equation}
If taking maximum over $\phi$ on the RHS is equivalent to taking maximum over $\psi$ on the LHS, then we get
\begin{equation}
    \lVert v_t \rVert_{H_{\mu(v)/\eps}^{-1}}^2 \approx \max_\phi \left\{ m \int_\Gamma \dfrac{2V_\perp}{m}\phi - |\phi_s|^2\;ds \right\} = \dfrac{1}{m}\lVert V_\perp \rVert_{H^{-1}(\Gamma)}^2
\end{equation}
, which accounts for where the mobility coefficient $m$ comes from, and also motivates why we use the movement limiter \eqref{eq:proxy} as a proxy. To justify (at least heuristically) why it suffices to take maximum over only a subset of $\psi$ that is constant along the normal direction to $\Gamma$ in a thin tubular neighborhood, take an \emph{arbitrary} $\psi$ defined on $\Omega$. For $\eps\ll\delta\ll 1$, 
\begin{equation}
    \int_\Omega 2v_t \psi - \dfrac{\mu(v)}{\eps}|\nabla \psi|^2\;dx \approx \int_{-\delta}^\delta \int_\Gamma \dfrac{2V_\perp}{\eps}q'\left( \dfrac{z}{\eps} \right)\psi \;ds\;dz - \int_{-\delta}^\delta \int_\Gamma\dfrac{\mu(q(z/\eps))}{\eps}\left( |\psi_s|^2 + |\psi_z|^2 \right)\;ds\;dz.
\end{equation}
We can increase the value of the RHS by modifying $\psi$ so that $\psi_z = 0$ in the thin tubular region on which $\mu(v)$ concentrates (without changing the first integral on the RHS by much). Since we are taking a \emph{maximum} over $\psi$ (in the definition of the $H_{\mu(v)/\eps}^{-1}$ metric), it is thus not a loss of generality to consider only $\psi$ that are constant in the normal direction to $\Gamma$ in a thin tubular neighborhood.

%% file: 3-model.tex
We first describe our phase-field method in the simplest setting with two solid phases and one vapor phase in 2D. In Section \ref{sec:extension}, we will extend our method to $N\geq 3$ solid phases in 3D. The evolution of the phases and the interfaces between them can be described by a vector-valued (see \cite{bronsardreitich,baldo}) order parameter $(u(x,t),v(x,t))$, $(x,t)\in\Omega\times[0,T]$. Here, we take our spatial domain to be a periodic square $\Omega = [0,1]^2$. To fix some terminology, we shall henceforth refer to the solid-vapor interface as the \emph{free surface} and the solid-solid interface as the \emph{grain boundary}.

\subsection{Triple-well potential}

First, we design a triple-well potential $W:\R^2 \to [0,+\infty)$ with wells $\bfalpha_1 = (-c,0)$, $\bfalpha_2 = (c,0)$ and $\bfalpha_3 = (0,1)$ representing solid phase 1, solid phase 2 and vapor phase respectively. We would like $W$ to have the property that the image of the minimizing geodesic $\bfgamma_{i,j}$ \cite{baldo} between each pair of wells $\bfalpha_i,\bfalpha_j$ is a straight line segment, i.e. 
\begin{equation}
    \bfgamma_{i,j}(s) = q(s)\bfalpha_j + (1-q(s))\bfalpha_i, \qquad q(-\infty) = 0, \qquad q(+\infty) = 1
\end{equation}
for some increasing function $q:\R\to\R$. $\bfgamma_{i,j}$ is also commonly referred to as a heteroclinic connection \cite{zuniga2016heteroclinic,monteil2018metric} between $\bfalpha_i$ and $\bfalpha_j$, describing the optimal 1-dimensional transition profile of the order parameter $(u,v)$ across a diffuse interface between the regions $\{(u,v)\approx\bfalpha_i\}$ and $\{(u,v)\approx\bfalpha_j\}$.

To systematically design a potential $W$ that satisfies this property, we first define 
\begin{equation}
    \phi_{-c}(u) \coloneqq \frac{1}{2} - \frac{u}{2c}, \qquad \phi_{c}(u) \coloneqq \frac{1}{2} + \frac{u}{2c}, \qquad u\in\R
\end{equation}
so that 
\begin{equation}\label{eq:barycenter}
    \begin{cases}
        \phi_{-c}(u) + \phi_c(u) = 1, &\forall u\in\R\\
        \phi_{-c}(-c) = \phi_c(c) = 1\\
        u = \phi_{-c}(u)(-c) + \phi_{c}(u)c, &\forall u\in\R.
    \end{cases}
\end{equation}
We then introduce the variables 
\begin{equation}\label{eq:varphi}
\begin{split}
    \varphi_1(u,v) &= \phi_{-c}(u) - \frac{v}{2}\\
    \varphi_2(u,v) &= \phi_{c}(u) - \frac{v}{2}\\
    \varphi_3(u,v) &= v
\end{split}
\end{equation}
and define 
\begin{equation}
    W(u,v) = \sum_{i=1}^3 B_i \varphi_i^2 (1-\varphi_i)^2
\end{equation}
where $B_i$ are positive constants to be chosen so that the desired surface tensions are induced along each interface. This potential $W$ has the property that $W\geq 0$ and 
\begin{equation}
\begin{aligned}
    W(u,v) = 0 &\iff \varphi_i(u,v) \in \{0,1\}, & i=1,2,3\\
    &\iff (u,v) \in \{\bfalpha_1,\bfalpha_2,\bfalpha_3\}, & \text{ by }\eqref{eq:barycenter}.
\end{aligned}
\end{equation}
Notice also that this potential can be written in the form $W(u,v) = \sum_{i=1}^3 B_i f(\varphi_i)$, where $f(s) = s^2(1-s)^2$ is the usual quartic double-well potential.

With this choice of potential, the diffuse approximation to perimeter is
\begin{equation}
    E_{\eps}(u,v) = \int_\Omega \frac{A_u\eps}{2}|\nabla u(x)|^2 + \frac{A_v\eps}{2}|\nabla v(x)|^2 + \frac{1}{\eps}W(u(x),v(x))\; dx
\end{equation}
For concreteness, we will choose 
\begin{equation}
    \begin{cases}
        c = \frac{\sqrt{3}}{2}\\
        A_u = 1\\
        A_v = 3\sigma_{sv} - \frac{3}{4}\\
        B_1 = B_2 = 3\\
        B_3 = 3(2\sigma_{sv} - 1)
    \end{cases}
\end{equation}
so that the induced surface tensions are $\sigma_{1,2} = 1$ along the grain boundary $\Gamma_{1,2}$ and $\sigma_{sv} > \frac{1}{2}$ along the free surface $\Gamma_{1,3}\cup\Gamma_{2,3}$. With these choices of parameters, the potential $W$ can also be written explicitly as
\begin{equation}
    W(u,v)
    = \frac{2}{3}u^4 - u^2 + \frac{3}{8}
    + 3u^2v^2
    + \bigg(6\sigma_{sv} - \frac{15}{4}\bigg)v^2
    - 6(2\sigma_{sv} - 1)v^3
    + \bigg(6\sigma_{sv} - \frac{21}{8}\bigg)v^4.
\end{equation}

One of the key implications of this choice of potential $W$ is that the minimizing geodesic $\bfgamma_{i,j}$ between each pair of wells $\bfalpha_i$ and $\bfalpha_j$ can be written explicitly (see Lemma \ref{lem:geodesics} in Section \ref{sec:extension}) and that its image is simply a straight line segment between them.

\subsection{Derivation of the PDE system from a minimizing-movement scheme}

As described in Section \ref{sec:background}, Mullins' model (\ref{eq:kss}) \& (\ref{eq:k}) together with the junction conditions (\ref{eq:attachment})-(\ref{eq:flux}) is a gradient flow of an energy that is given by the weighted total perimeter, with respect to a metric ($L^2$ along the grain boundary, $H^{-1}$ along the free surface). A natural way to approximate this gradient flow structure using a phase-field method is to start with a minimizing movement scheme to advance from one time step to the next:
\begin{equation}\label{eq:minmov}
    (u_{n+1},v_{n+1}) \in \argmin_{(u,v)} \bigg\{ E_\eps (u,v) + \frac{\eps}{2\delta t}\lVert v-v_n \rVert_{H_{\mu_n}^{-1}}^{2} + \frac{\eps}{2\delta t}\int_\Omega \Phi_n(u,v)^2\;dx \;:\; \int_\Omega v\;dx =  \int_\Omega v_n\;dx\bigg\}
\end{equation}
The first term $E_\eps (u,v)$ is the diffuse approximation to the weighted total perimeter. The second term $\frac{\eps}{2\delta t}\lVert v-v_n \rVert_{H_{\mu_n}^{-1}}^{2}$ approximates the $H^{-1}$ perturbation to the free surface in the normal direction. The remaining task is to design a movement-limiter $\Phi_n(u,v)^2$ that approximates $(u-u_n)^2\big|_{\Gamma_{1,2}}$, i.e. $L^2$ perturbation to the grain boundary in the normal direction. Define
\begin{equation}
    \Phi_n(u,v) \coloneqq (1-v_n)(u-u_n) + u_n(v-v_n).
\end{equation}
To understand the contribution of $\Phi_n(u,v)$ at different spatial locations, we first assume that the order parameters $(u,v),(u_n,v_n)$ approximate the optimal one-dimensional profiles. To this end, let $\Gamma_{1,2}$ and $\Gamma_{v}\coloneqq\Gamma_{1,3}\cup\Gamma_{2,3}$ be the grain boundary and free surface approximated by the diffuse transition layers of $(u,v)$. Similarly, let $\Gamma_{1,2}^n,\Gamma_v^n$ be the grain boundary and free surface approximated by the diffuse transition layers of $(u_n,v_n)$. Then
\begin{equation}
    \begin{aligned}
        (u,v)|_{\Gamma_{1,2}} \approx \bfgamma_{1,2} \left( \frac{d_{\Gamma_{1,2}}}{\eps}\right), \quad  (u,v)|_{\Gamma_{v}} \approx \bfgamma_{i,j} \left( \frac{d_{\Gamma_{v}}}{\eps}\right), \quad (i,j)\in\{(1,3),(2,3)\}\\
        (u_n,v_n)|_{\Gamma_{1,2}^n} \approx \bfgamma_{1,2} \left( \frac{d_{\Gamma_{1,2}^n}}{\eps}\right), \quad (u_n,v_n)|_{\Gamma_{v}^n} \approx \bfgamma_{i,j} \left( \frac{d_{\Gamma_{v}^n}}{\eps}\right), \quad (i,j)\in\{(1,3),(2,3)\}
    \end{aligned}
\end{equation}
where $d_{\Gamma}$ denotes the signed distance function to $\Gamma$ and we choose the convention that $d_{\Gamma_{1,2}}, d_{\Gamma_{1,2}^n} < 0$ in the interior of solid phase 1. Using \eqref{eq:geodesic}, we have that $u_n \approx \pm \frac{\sqrt{3}}{2}(1-v_n)$ along the free surface $\Gamma_v^n$ and $u \approx \pm \frac{\sqrt{3}}{2}(1-v)$ along the free surface $\Gamma_v$. Thus, we deduce the following properties of $\Phi_n(u,v)$ at different spatial locations:
\begin{itemize}
    \item Away from interfaces: $v\approx v_n \approx 0,1 \implies \Phi_n(u,v) \approx 0$
    \item Near the free surface: 
    \begin{equation}
    \begin{split}
        \Phi_n(u,v) &= (1-v_n)(u-u_n) + u_n(v-v_n)\\
        &\approx (1-v_n)(u-u_n) \pm \frac{\sqrt{3}}{2}(1-v_n)(v-v_n)\\
        &\approx \mp \frac{\sqrt{3}}{2}(1-v_n)(v-v_n) \pm \frac{\sqrt{3}}{2}(1-v_n)(v-v_n)\\
        &= 0
    \end{split}
    \end{equation}
    \item Near the grain boundary, away from the free surface: $v\approx v_n\approx 0 \implies \Phi_n(u,v)\approx u-u_n$.
\end{itemize}
Thus, we see that $\Phi_n(u,v)$ approximately vanishes everywhere in the spatial domain except near the grain boundary, where it is approximately $u-u_n$. This means that the term $\frac{\eps}{2\delta t}\int_\Omega \Phi_n(u,v)^2\;dx$ in \eqref{eq:minmov} approximates the $L^2$ perturbations to the grain boundary in the normal direction, as intended.

The Euler-Lagrange equations of \eqref{eq:minmov} for optimal $(u_{n+1},v_{n+1})$ are
\begin{equation}
    \begin{cases}
        -\eps\Delta u_{n+1} + \dfrac{1}{\eps}\dfrac{\partial W}{\partial u}(u_{n+1},v_{n+1}) + \dfrac{\eps}{\delta t}\Phi_n(u_{n+1},v_{n+1})(1-v_n) = 0 \\\\
        -A_v\eps \Delta v_{n+1} + \dfrac{1}{\eps}\dfrac{\partial W}{\partial v}(u_{n+1},v_{n+1}) + \dfrac{\eps}{\delta t}\Phi_n(u_{n+1},v_{n+1})u_n + \dfrac{\eps}{\delta t}\mathcal{L}_n^{-1}(v_{n+1}-v_n) = 0.
    \end{cases}
\end{equation}
Formally, the limiting PDE system as $\delta t \to 0$ is
\begin{equation}\label{eq:pde}
    \begin{cases}
        (1-v)\left( (1-v)u_t + uv_t \right) = \Delta u - \dfrac{1}{\eps^2}\dfrac{\partial W}{\partial u}(u,v)\\\\
        v_t = -\nabla\cdot \bigg\{ \mu(v)\nabla \left( A_v \Delta v - \dfrac{1}{\eps^2}\dfrac{\partial W}{\partial v}(u,v) - u\left( (1-v)u_t + uv_t \right) \right) \bigg\}
    \end{cases}
\end{equation}
where $\mu$ is the regularized version of the degenerate mobility
\begin{equation}\label{eq:regmobility}
    \mu(v) = 12 v^2 (1-v)^2 + \eps^2.
\end{equation}
The normalization factor of 12 ensures that the induced mobility (see Section \ref{subseq:mobility}) is equal to 1.

%% file: 4-algorithm.tex
Since \eqref{eq:pde} was derived from the minimizing-movement scheme \eqref{eq:minmov}, it is very natural to also use \eqref{eq:minmov} as the time-stepping scheme for our numerical simulations. Writing the term $\lVert v-v_n \rVert_{H_{\mu_n}^{-1}}^{2}$ as a maximum value, \eqref{eq:minmov} can be expressed as a saddle-point problem
\begin{equation}\label{eq:saddlept}
\begin{split}
    (u_{n+1},v_{n+1}) \in \argmin_{u,v} \max_{\psi} \bigg\{  &\int_\Omega \dfrac{1}{2}|\nabla u|^2 + \dfrac{A_v}{2}|\nabla v|^2 + \dfrac{1}{\eps^2}W(u,v) + \dfrac{1}{2\delta t}\Phi_n(u,v)^2\\
    &+ (v-v_n)\psi - \dfrac{\delta t}{2}\mu_n |\nabla \psi|^2 \; dx     \;:\; \int_\Omega v\;dx =  \int_\Omega v_n\;dx, \; \int_\Omega \psi \;dx = 0\bigg\}.
\end{split}
\end{equation}
Numerically, one can compute approximate solutions to this saddle-point problem using an iterative algorithm. For simplicity, we adopt a basic alternating scheme: given $(u_n,v_n,\psi_n)$, initialize $(u^0,v^0,\psi^0) = (u_n,v_n,\psi_n)$ and for $0\leq k\leq m-1$ solve:
\begin{equation}
    \begin{cases}
        \displaystyle
        u^{k+1} \in \argmin_u \bigg\{ \int_\Omega \dfrac{1}{2}|\nabla u|^2 + \dfrac{1}{\eps^2}W(u,v^k) + \dfrac{1}{2\delta t}\Phi_n(u,v^k)^2 + \dfrac{1}{2C_u}(u-u^k)^2\;dx\bigg\}\\\\
        \displaystyle v^{k+1} \in \argmin_v \bigg\{ \int_\Omega \dfrac{A_v}{2}|\nabla v|^2 + \dfrac{1}{\eps^2}W(u^{k+1},v) + \dfrac{1}{2\delta t}\Phi_n(u^{k+1},v)^2 + v\psi^k + \dfrac{1}{2C_v}(v-v^k)^2 \;dx \;:\; \int_\Omega v\;dx =  \int_\Omega v_n\;dx \bigg\}\\\\
        \displaystyle \psi^{k+1} \in \argmin_\psi \bigg\{  \int_\Omega \dfrac{\delta t}{2}\mu_n |\nabla \psi|^2 - (v^{k+1}-v_n)\psi + \dfrac{1}{2C_\psi}(\psi-\psi^k)^2\;dx  \;:\; \int_\Omega \psi \;dx = 0 \bigg\}
    \end{cases}
\end{equation}
and finally set $(u_{n+1},v_{n+1},\psi_{n+1}) = (u^m,v^m,\psi^m)$.

Since $W$ is non-convex and $\Phi_n^2$ is quadratic but with non-constant coefficients, we shall replace them with their linearizations (at the preceding iterates). For the $\psi-$update, we introduce a convex-splitting approach: let $\mu_{max} \geq \max_{x\in\Omega}\mu_n(x)$ and write
\begin{equation}
    \int_\Omega \dfrac{\delta t}{2}\mu_n |\nabla \psi|^2 \;dx = \int_\Omega \dfrac{\delta t}{2}(\mu_n-\mu_{max}) |\nabla \psi|^2\;dx + \int_\Omega \dfrac{\delta t}{2}\mu_{max} |\nabla \psi|^2\;dx.
\end{equation}
The first term (concave) will be treated explicitly while the second term (convex) will be treated implicitly. The resulting scheme is
\begin{equation}\label{eq:update_opt}
    \begin{cases}
        \displaystyle
        u^{k+1} = \argmin_u \bigg\{ \int_\Omega \dfrac{1}{2}|\nabla u|^2 + \dfrac{1}{\eps^2}\dfrac{\partial W}{\partial u}(u^k,v^k)u + \dfrac{1}{\delta t}\Phi_n(u^k,v^k)(1-v_n)u + \dfrac{1}{2C_u}(u-u^k)^2\;dx\bigg\}\\\\
        \displaystyle v^{k+1} = \argmin_v \bigg\{ \int_\Omega \dfrac{A_v}{2}|\nabla v|^2 + \dfrac{1}{\eps^2}\dfrac{\partial W}{\partial v}(u^{k+1},v^k)v + \dfrac{1}{\delta t}\Phi_n(u^{k+1},v^k)u_n v + v\psi^k + \dfrac{1}{2C_v}(v-v^k)^2 \;dx \;:\; \int_\Omega v\;dx =  \int_\Omega v_n\;dx \bigg\}\\\\
        \displaystyle \psi^{k+1} = \argmin_\psi \bigg\{  \int_\Omega \dfrac{\delta t}{2}\mu_{max} |\nabla \psi|^2
        -\delta t \nabla\cdot \left( (\mu_n-\mu_{max})\nabla\psi^k \right)\psi
        - (v^{k+1}-v_n)\psi + \dfrac{1}{2C_\psi}(\psi-\psi^k)^2\;dx  \;:\; \int_\Omega \psi \;dx = 0 \bigg\}
    \end{cases}
\end{equation}
for $0\leq k\leq m-1$. 

\begin{remark}
Numerical evidence from our experiments below suggest that when $\eps \sim \delta x$ (as is typically done in phase-field literature), stability requires $\delta t \sim \eps^2 \sim (\delta x)^2$, as is easily understood from the terms treated explicitly in our discretization.
We anticipate that the number of iterations $m$ required to compute a sufficiently accurate optimizer of \eqref{eq:saddlept} at every time step may depend on various factors (for example, the size of the regularization $\delta$ in the mobility \eqref{eq:regmobility}).
Our experiments suggest per time step complexity $\sim \frac{Nlog N}{\sqrt{\delta}}$, where $N$ is the number of points in the spatial grid; hence the dependence on the regularization parameter $\delta$ is mild.
In the present study, we shall focus on demonstrating the convergence of \eqref{eq:pde} to the desired sharp-interface limit (i.e. \eqref{eq:kss}-\eqref{eq:potential}) and postpone detailed investigations of computational complexity to a future study.
\end{remark}

%% file: 5-numerics.tex
The update steps in \eqref{eq:update_opt} can be written as
\begin{equation}\label{eq:updates}
\begin{cases}
u^{k+1} &= \displaystyle\left(1-C_u\Delta\right)^{-1} \left[u^k -\frac{C_u}{\eps^2}\frac{\partial W}{\partial u}(u^k,v^k) -\frac{C_u}{\delta t} \Phi_n(u^k,v^k)(1-v_n)\right],\\\\
v^{k+1} &= \displaystyle\left(1-C_v A_v\Delta\right)^{-1}\left[v^k-C_v\mathcal{P}_0\left(
\frac{1}{\eps^2}\frac{\partial W}{\partial v}(u^{k+1},v^k)+\frac{1}{\delta t}\Phi_n(u^{k+1},v^k)u_n +\psi^k \right) \right], \\\\
\psi^{k+1} &= \displaystyle\left(1-C_\psi\delta t\,\mu_{max}\Delta\right)^{-1}\mathcal{P}_0
\left[\psi^k +C_\psi\delta t\, \nabla\cdot\left((\mu_n-\mu_{max})\nabla\psi^k\right)+C_\psi(v^{k+1}-v_n)\right],
\end{cases}
\end{equation}
where $\mathcal{P}_0$ projects onto the mean-zero subspace. The spatial domain is the periodic unit square $\Omega = [0,1]^2$, discretized into $n=256, 512, 1024, 2048$ grid points. $\eps = 4 \delta x$ and $\delta t = C \eps^2$. Inversions of the constant coefficient elliptic operators are handled using FFT. Forward and backward differences are used for the gradient and divergence operators respectively. We fix $m=400$ saddle point iterations per time step for all of our simulations. In the following simulations, the black curves represent the initial condition. The red curves represent the benchmark, computed using a front-tracking method (explicit parametrization of the curves) \cite{bronsardwetton}. In the spirit of \cite{almgren_taylor_wang,Luckhaus95}, where interfacial evolution problems are formulated in terms of the underlying sets (of finite perimeter), we measure the error between the benchmark solution and the phase-field approximation (equation \eqref{eq:pde}) using the symmetric difference area of each phase: Let $\Sigma_1^\text{ex}(T)$, $\Sigma_2^\text{ex}(T)$, $\Sigma_3^\text{ex}(T)\subset \Omega$ denote the regions occupied by solid phase 1, solid phase 2 and vapor phase respectively (for the benchmark solution at final time $T$). Let $\Sigma_1^\text{pf}(T)$, $\Sigma_2^\text{pf}(T)$, $\Sigma_3^\text{pf}(T)\subset \Omega$ be the corresponding regions computed from the phase-field approximation:
\begin{equation}
    \Sigma_i^\text{pf}(T) \coloneqq \left\{ x\in\Omega \;:\; \lvert (u(x,T),v(x,T)) - \bfalpha_i \rvert < 0.1 \right\}, \qquad i=1,2,3.
\end{equation}
The error is measured by
\begin{equation}
    \dfrac{1}{3}\sum_{i=1}^3 \text{Area}\left( \Sigma_i^\text{ex}(T)\Delta \Sigma_i^\text{pf}(T) \right).
\end{equation}

\newpage

\subsection{Experiment 1}

\begin{figure}[H]
    \centering

    \subfloat[$n=256$]{%
        \includegraphics[width=.30\linewidth,height=.20\textheight,
            keepaspectratio,trim=20cm 0cm 20cm 0cm,clip]{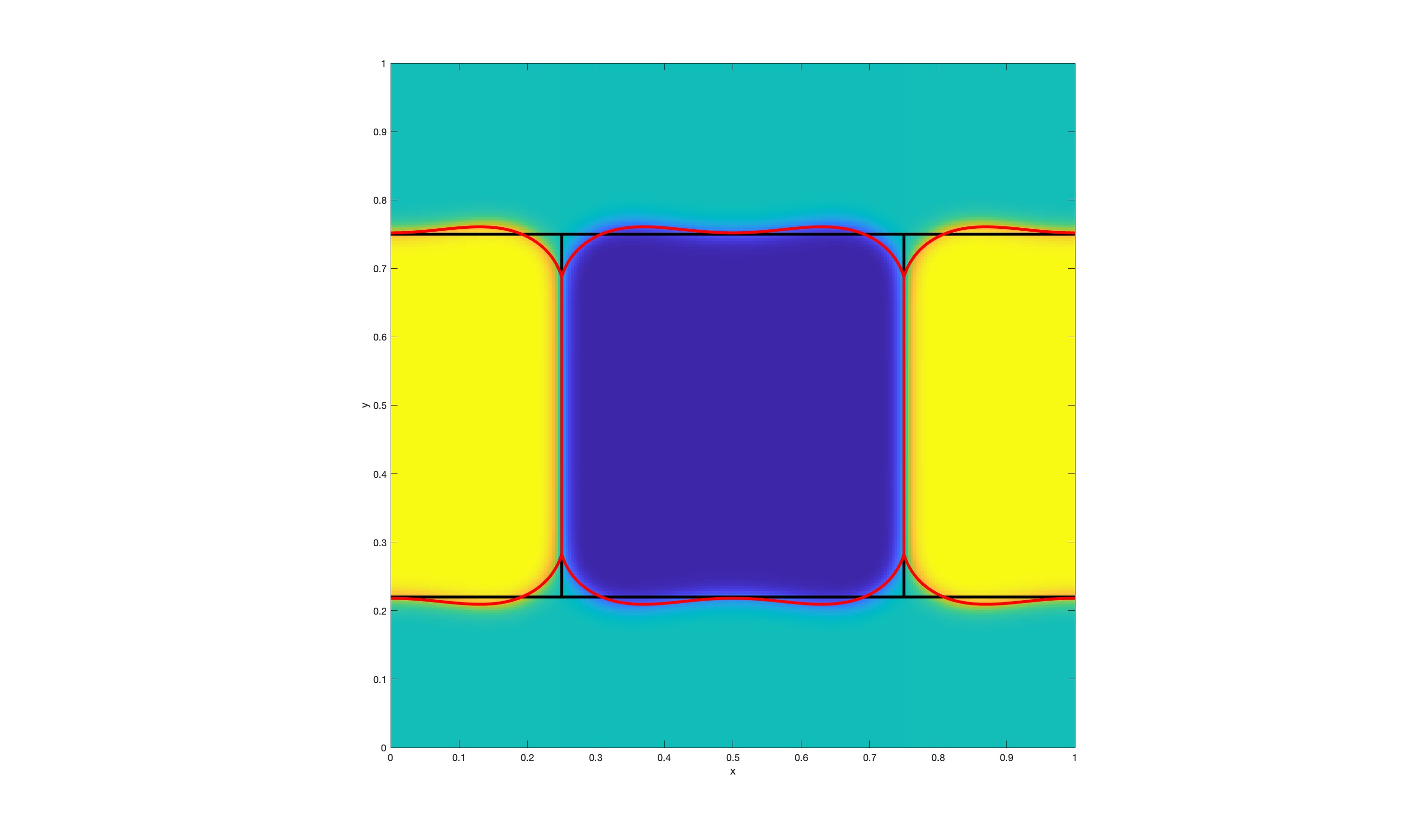}%
        \label{subfig:config1_256}%
    }\hfill
    \subfloat[$n=512$]{%
        \includegraphics[width=.30\linewidth,height=.20\textheight,
            keepaspectratio,trim=20cm 0cm 20cm 0cm,clip]{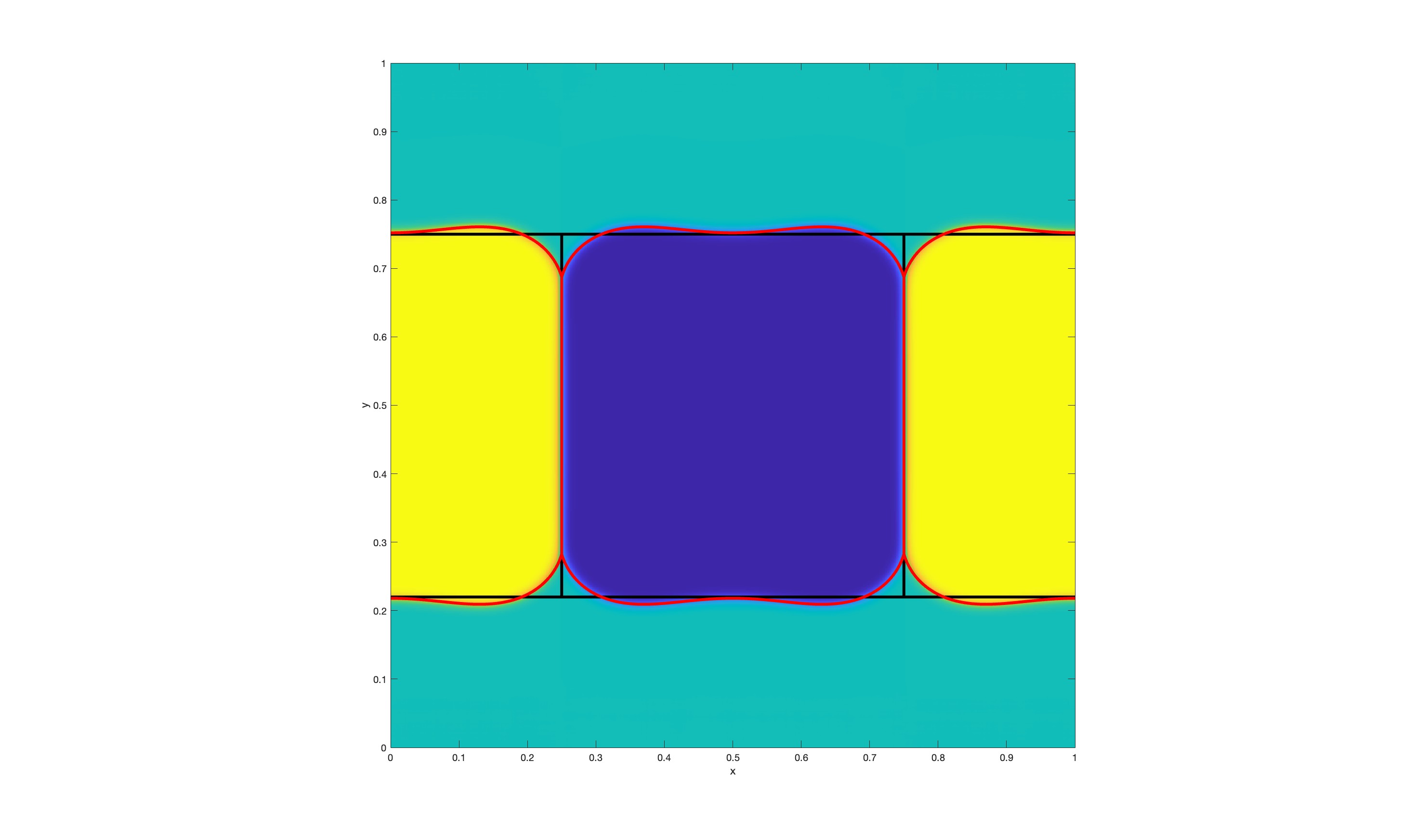}%
        \label{subfig:config1_512}%
    }\hfill
    \subfloat[$n=1024$]{%
        \includegraphics[width=.30\linewidth,height=.20\textheight,
            keepaspectratio,trim=20cm 0cm 20cm 0cm,clip]{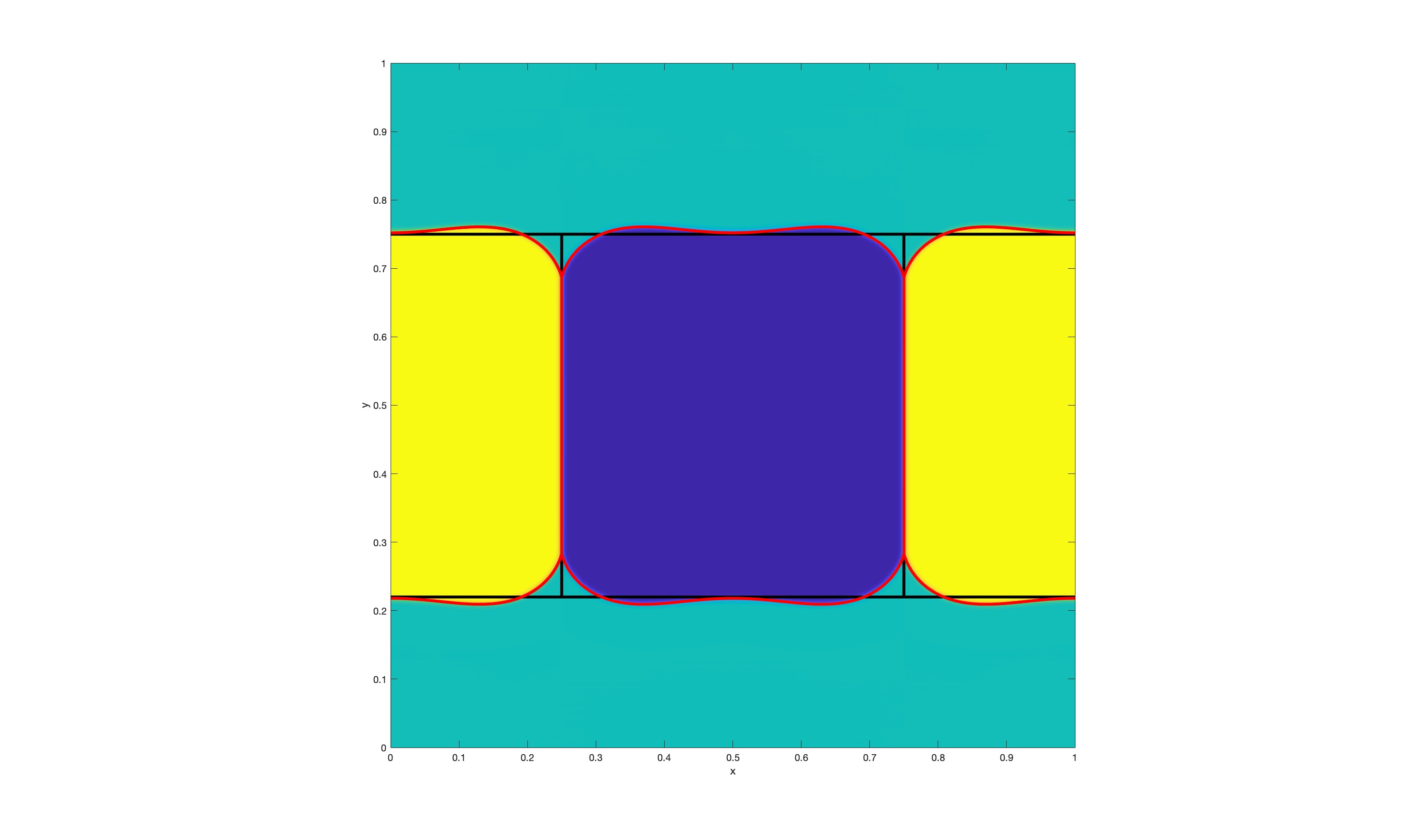}%
        \label{subfig:config1_1024}%
    }

    \par\vspace{6pt}

    \subfloat[$n=2048$]{%
        \includegraphics[width=.30\linewidth,height=.20\textheight,
            keepaspectratio,trim=20cm 0cm 20cm 0cm,clip]{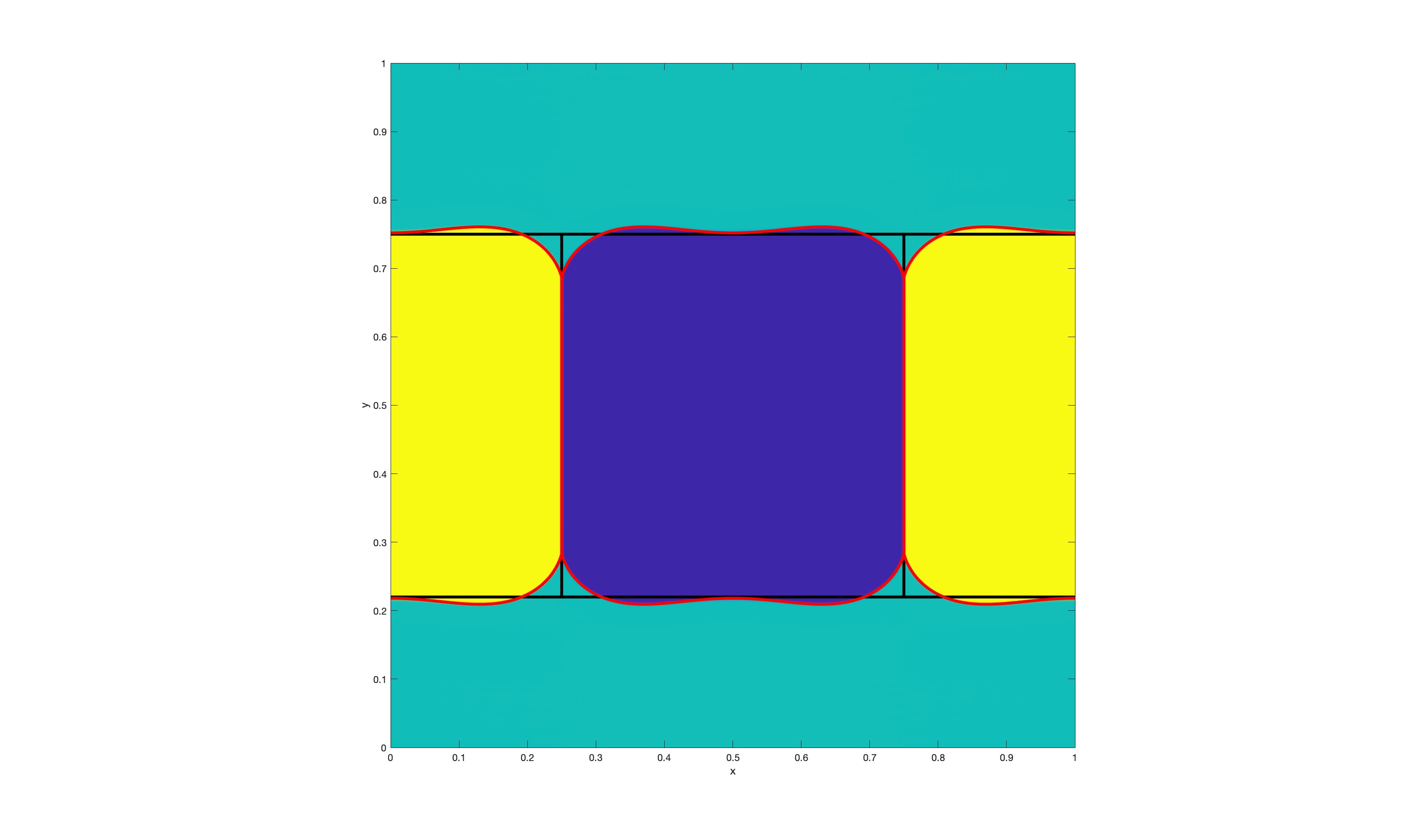}%
        \label{subfig:config1_2048}%
    }\hspace{.06\linewidth}
    \subfloat[Triple junction]{%
        \includegraphics[width=.30\linewidth,height=.20\textheight,
            keepaspectratio,trim=20cm 0cm 20cm 0cm,clip]{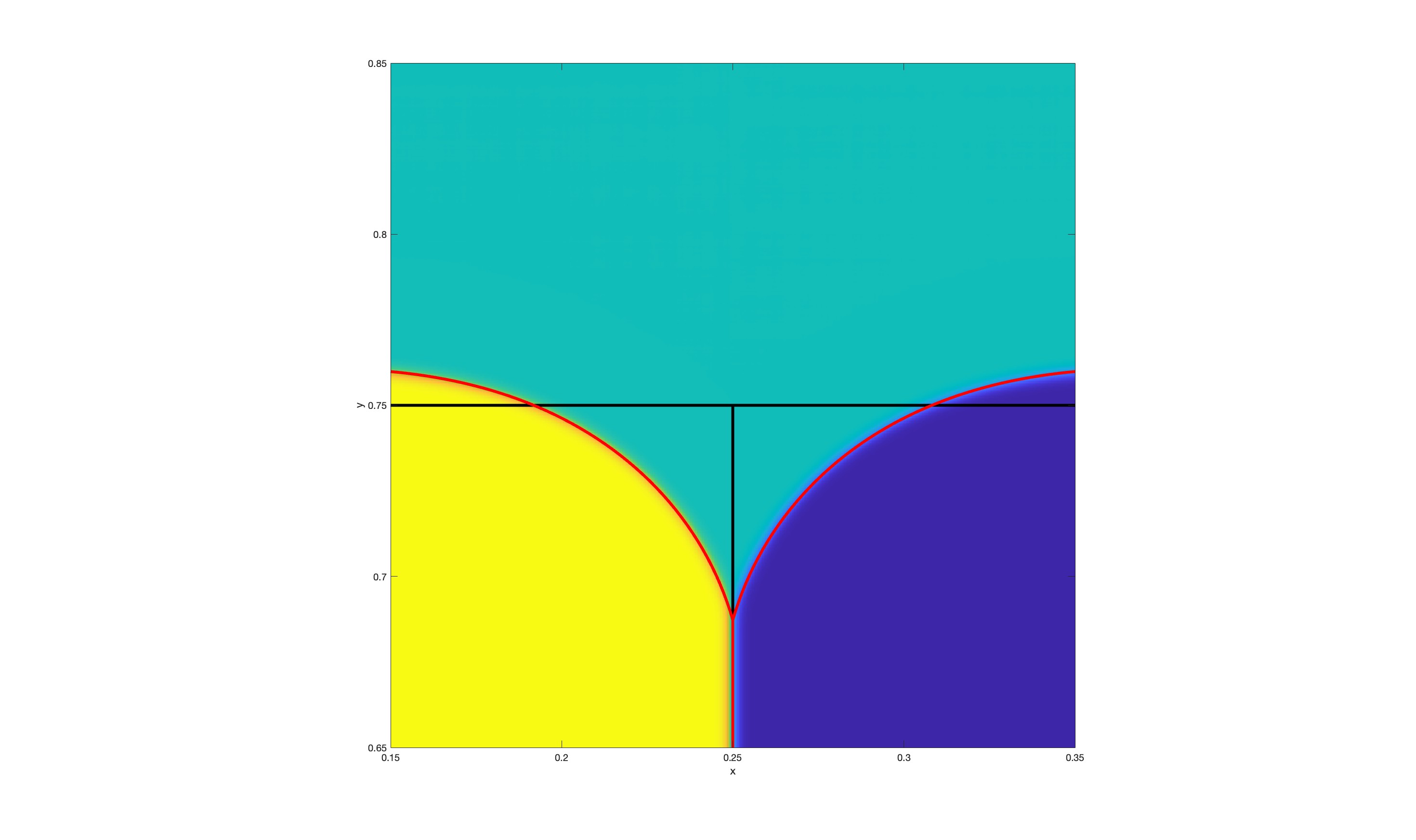}%
        \label{subfig:config1_zoom}%
    }

    \caption{(Experiment 1) Convergence study of a configuration with two solid phases (blue and yellow) and a vapor phase (teal). Surface tension of the free surface $\sigma_{sv} = 0.52$. Final time $T = 2\times 10^{-5}.$}
    \label{fig:config1}

    \par\vspace{10pt}

    \begin{minipage}[c]{.56\linewidth}
        \centering
        \renewcommand{\arraystretch}{1.2}
        \setlength{\tabcolsep}{4pt}
        \resizebox{\linewidth}{!}{%
            \begin{tabular}{|l|l|l|l|l|}
                \hline
                $\delta x$ & $\varepsilon$ & $\delta t$ & Error & Order \\ \hline
                1/256  & 4/256  & $2.50\times10^{-6}$ & 0.0402 & -     \\ \hline
                1/512  & 4/512  & $6.06\times10^{-7}$ & 0.0203 & 0.986 \\ \hline
                1/1024 & 4/1024 & $1.53\times10^{-7}$ & 0.0102 & 0.993 \\ \hline
                1/2048 & 4/2048 & $3.82\times10^{-8}$ & 0.0051 & 1.000 \\ \hline
            \end{tabular}%
        }
        \captionof{table}{Table of errors for Experiment 1}
    \end{minipage}\hfill
    \begin{minipage}[c]{.40\linewidth}
        \centering
        \includegraphics[width=\linewidth,height=.22\textheight,keepaspectratio]{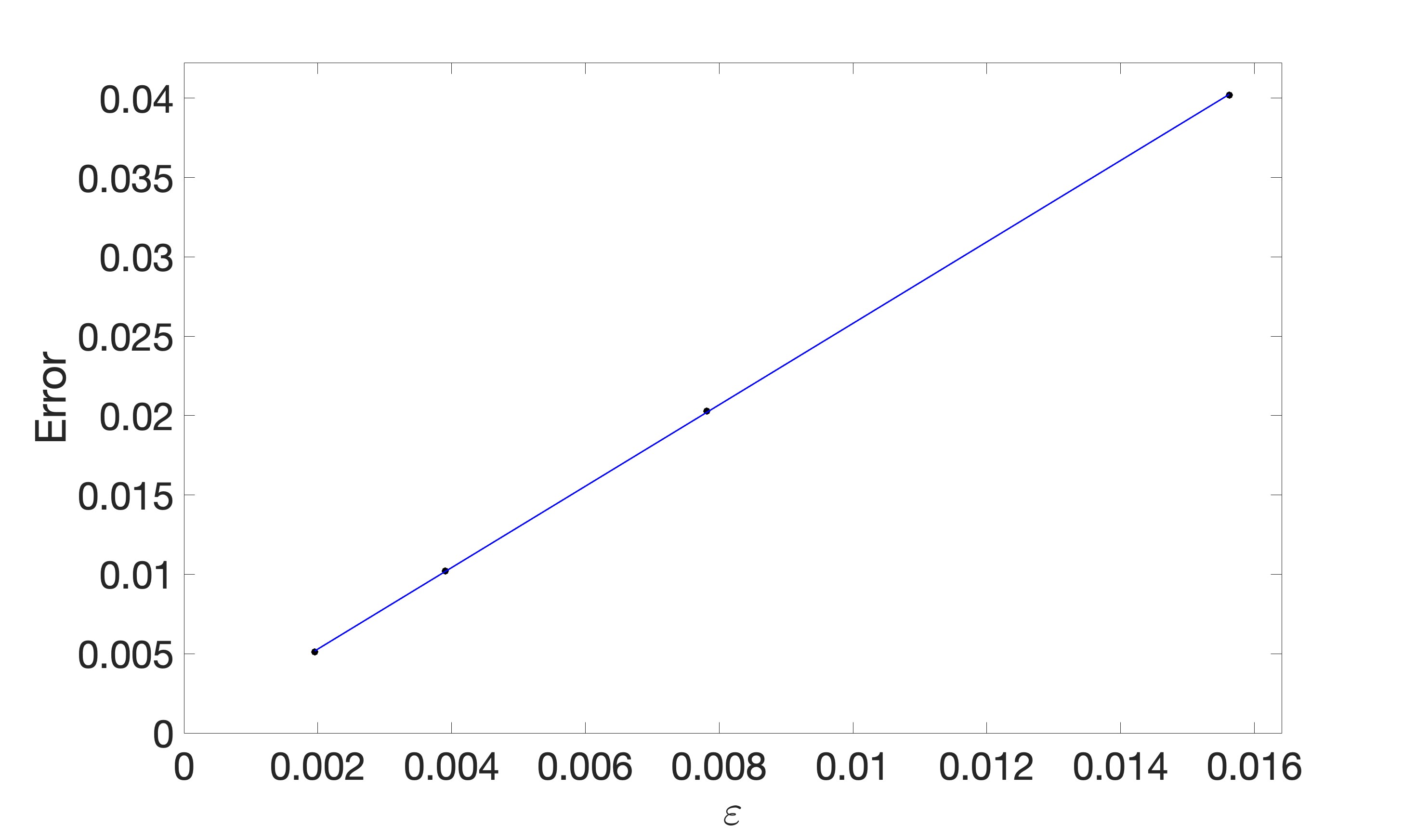}
        \captionof{figure}{Plot of error against $\eps$ for Experiment 1}
    \end{minipage}
\end{figure}

\newpage

\subsection{Experiment 2}

\begin{figure}[H]
    \centering

    \subfloat[$n=256$]{%
        \includegraphics[width=.30\linewidth,height=.20\textheight,
            keepaspectratio,trim=20cm 0cm 20cm 0cm,clip]{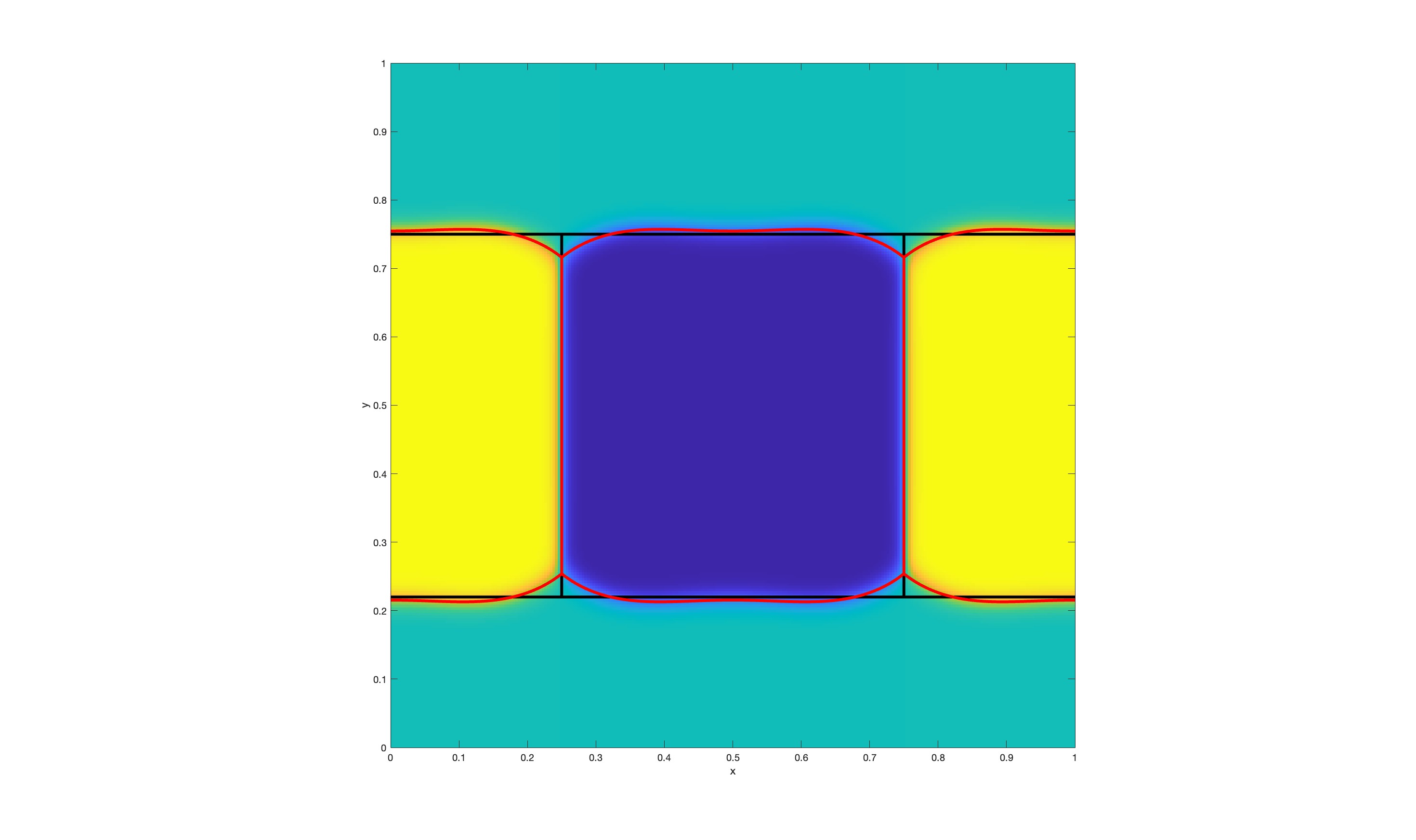}%
        \label{subfig:config2_256}%
    }\hfill
    \subfloat[$n=512$]{%
        \includegraphics[width=.30\linewidth,height=.20\textheight,
            keepaspectratio,trim=20cm 0cm 20cm 0cm,clip]{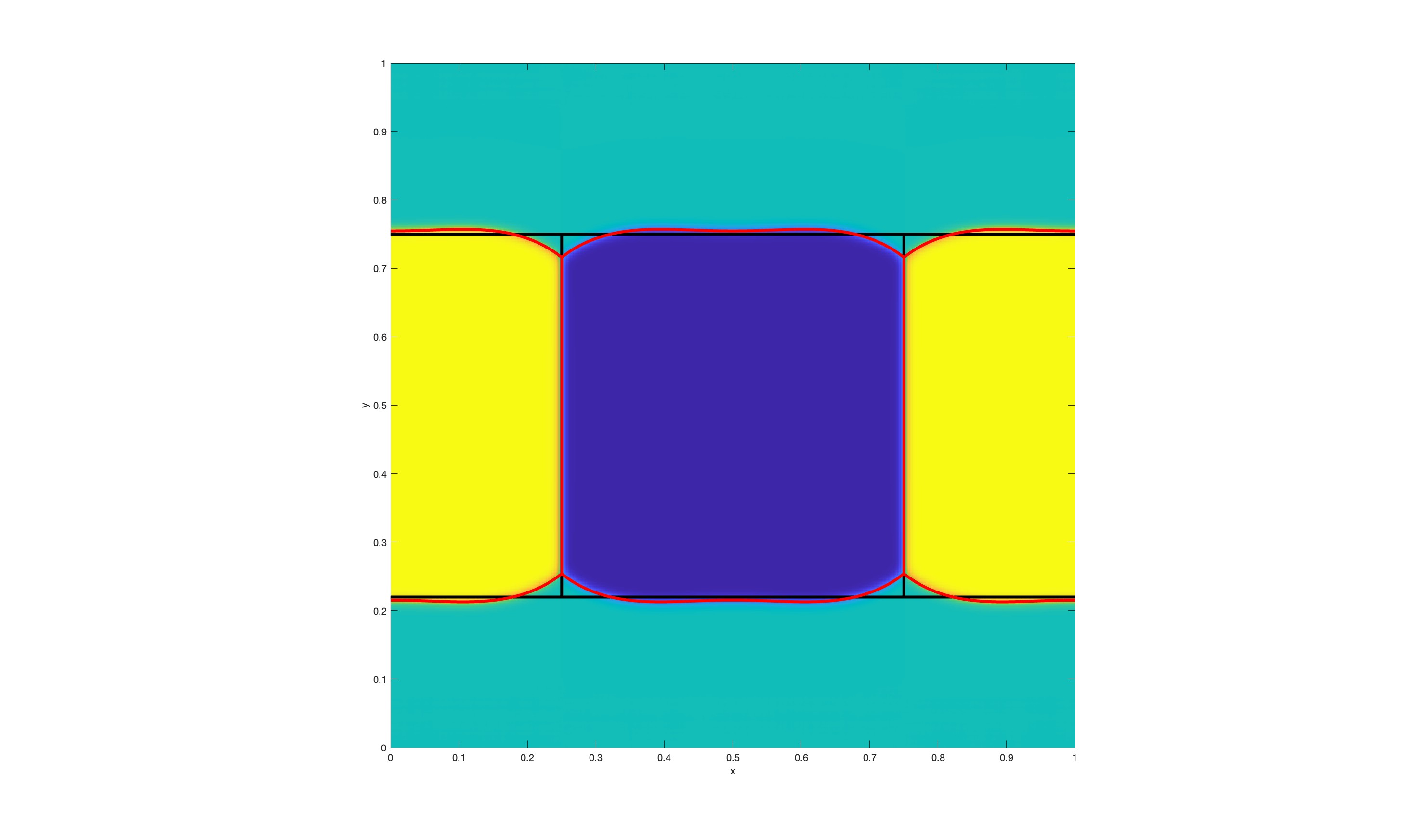}%
        \label{subfig:config2_512}%
    }\hfill
    \subfloat[$n=1024$]{%
        \includegraphics[width=.30\linewidth,height=.20\textheight,
            keepaspectratio,trim=20cm 0cm 20cm 0cm,clip]{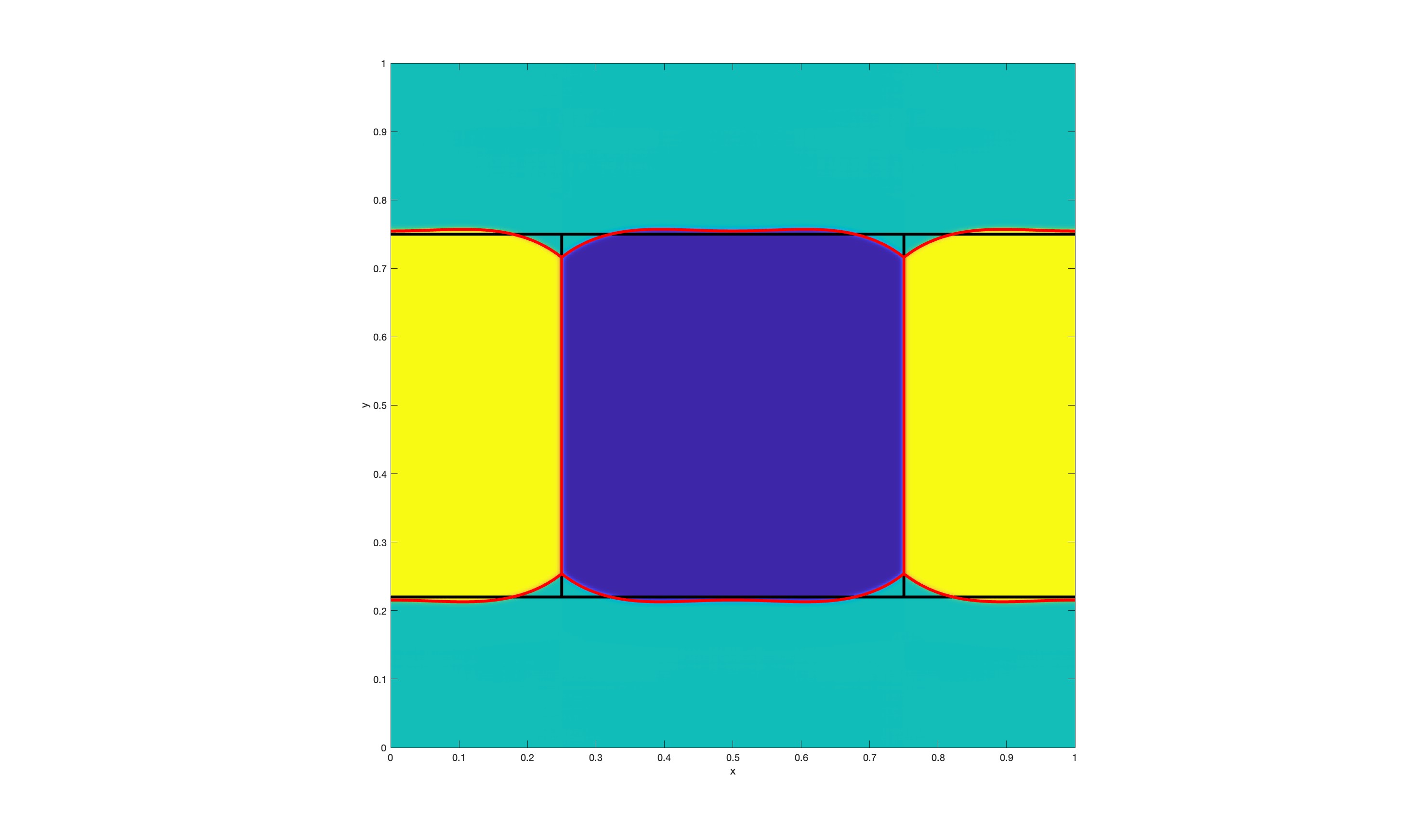}%
        \label{subfig:config2_1024}%
    }

    \par\vspace{6pt}

    \subfloat[$n=2048$]{%
        \includegraphics[width=.30\linewidth,height=.20\textheight,
            keepaspectratio,trim=20cm 0cm 20cm 0cm,clip]{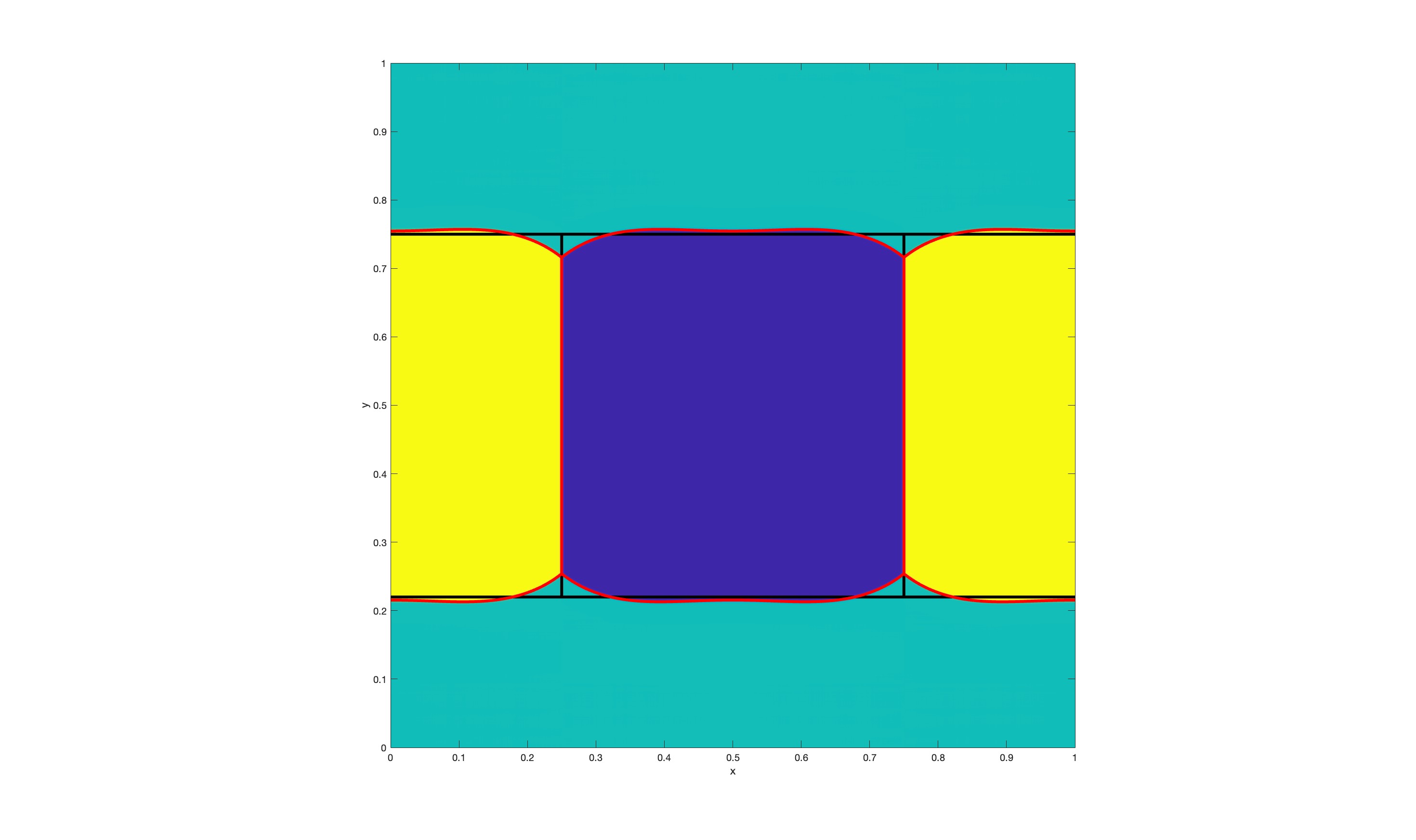}%
        \label{subfig:config2_2048}%
    }\hspace{.06\linewidth}
    \subfloat[Triple junction]{%
        \includegraphics[width=.30\linewidth,height=.20\textheight,
            keepaspectratio,trim=20cm 0cm 20cm 0cm,clip]{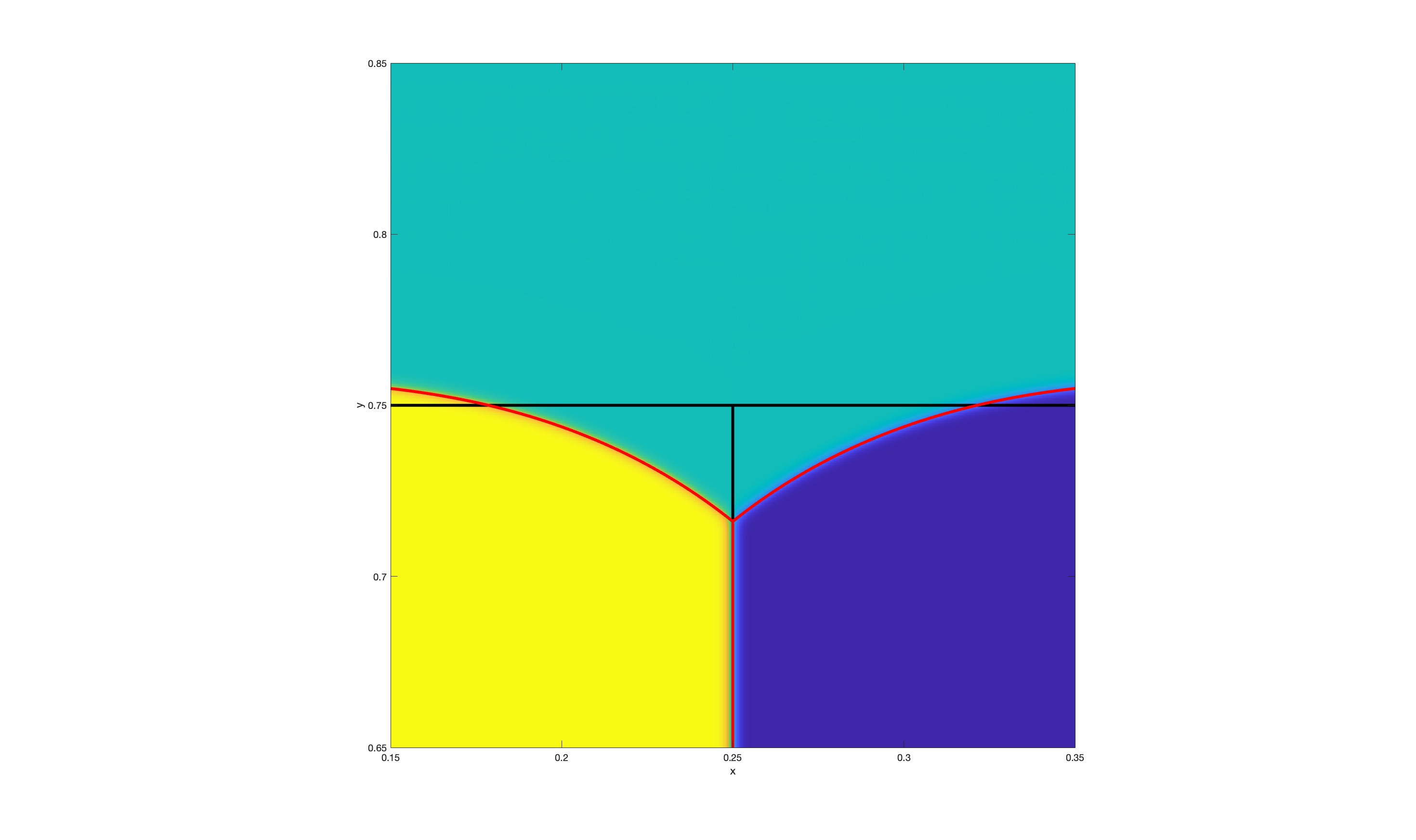}%
        \label{subfig:config2_zoom}%
    }

    \caption{(Experiment 2) Convergence study of a configuration with two solid phases (blue and yellow) and a vapor phase (teal). Surface tension of the free surface $\sigma_{sv} = 0.8$. Final time $T = 2\times 10^{-5}.$}
    \label{fig:config2}

    \par\vspace{10pt}

    \begin{minipage}[c]{.56\linewidth}
        \centering
        \renewcommand{\arraystretch}{1.2}
        \setlength{\tabcolsep}{4pt}
        \resizebox{\linewidth}{!}{%
            \begin{tabular}{|l|l|l|l|l|}
                \hline
                $\delta x$ & $\varepsilon$ & $\delta t$ & Error & Order \\ \hline
                1/256  & 4/256  & $2.50\times10^{-6}$ & 0.0366 & -     \\ \hline
                1/512  & 4/512  & $6.06\times10^{-7}$ & 0.0189 & 0.953 \\ \hline
                1/1024 & 4/1024 & $1.53\times10^{-7}$ & 0.0100 & 0.918 \\ \hline
                1/2048 & 4/2048 & $3.82\times10^{-8}$ & 0.0050 & 1.000 \\ \hline
            \end{tabular}%
        }
        \captionof{table}{Table of errors for Experiment 2}
    \end{minipage}\hfill
    \begin{minipage}[c]{.40\linewidth}
        \centering
        \includegraphics[width=\linewidth,height=.22\textheight,keepaspectratio]{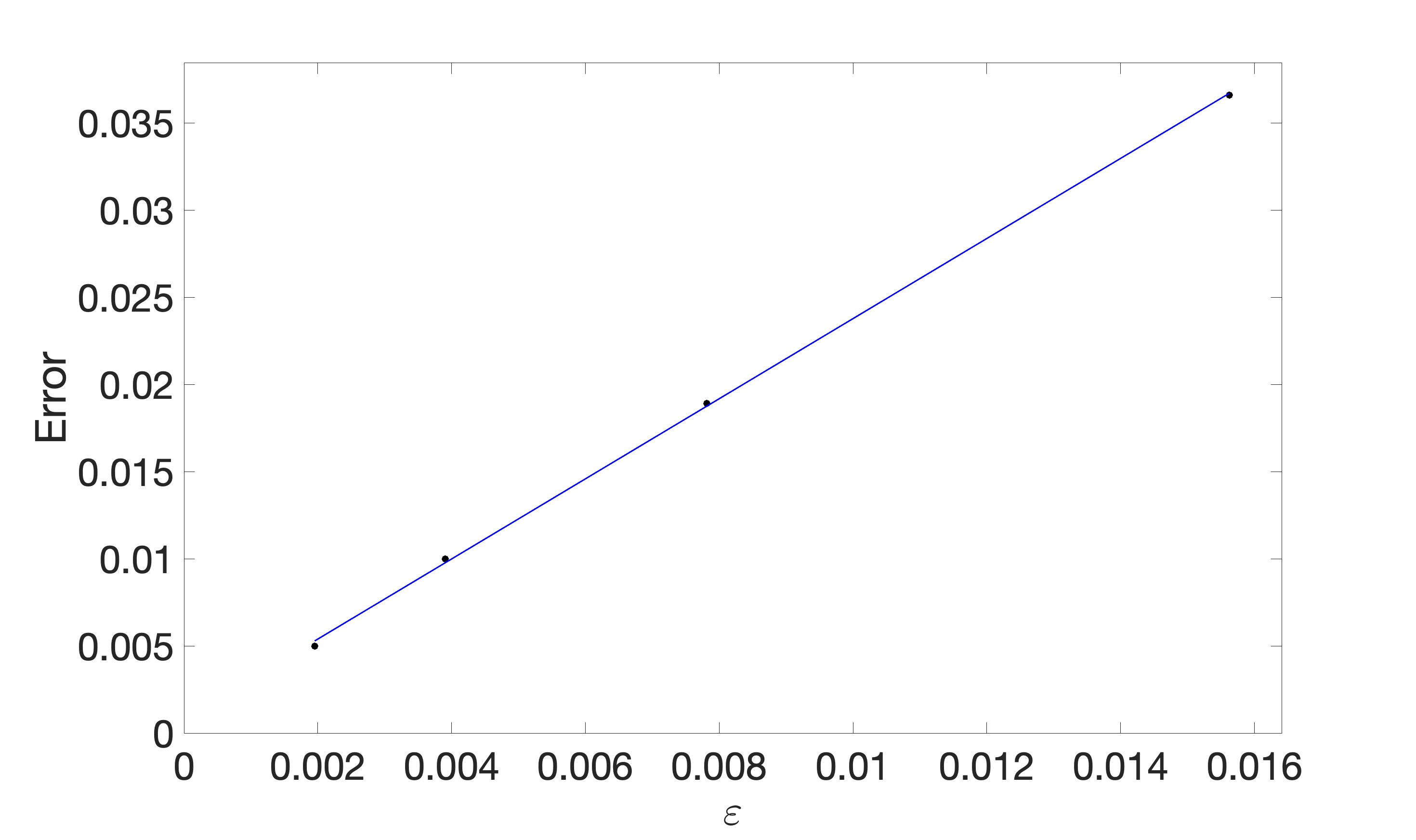}
        \captionof{figure}{Plot of error against $\eps$ for Experiment 2}
    \end{minipage}
\end{figure}

\newpage

\subsection{Experiment 3}

\begin{figure}[H]
    \centering

    \subfloat[$n=256$]{%
        \includegraphics[width=.30\linewidth,height=.20\textheight,
            keepaspectratio,trim=20cm 0cm 20cm 0cm,clip]{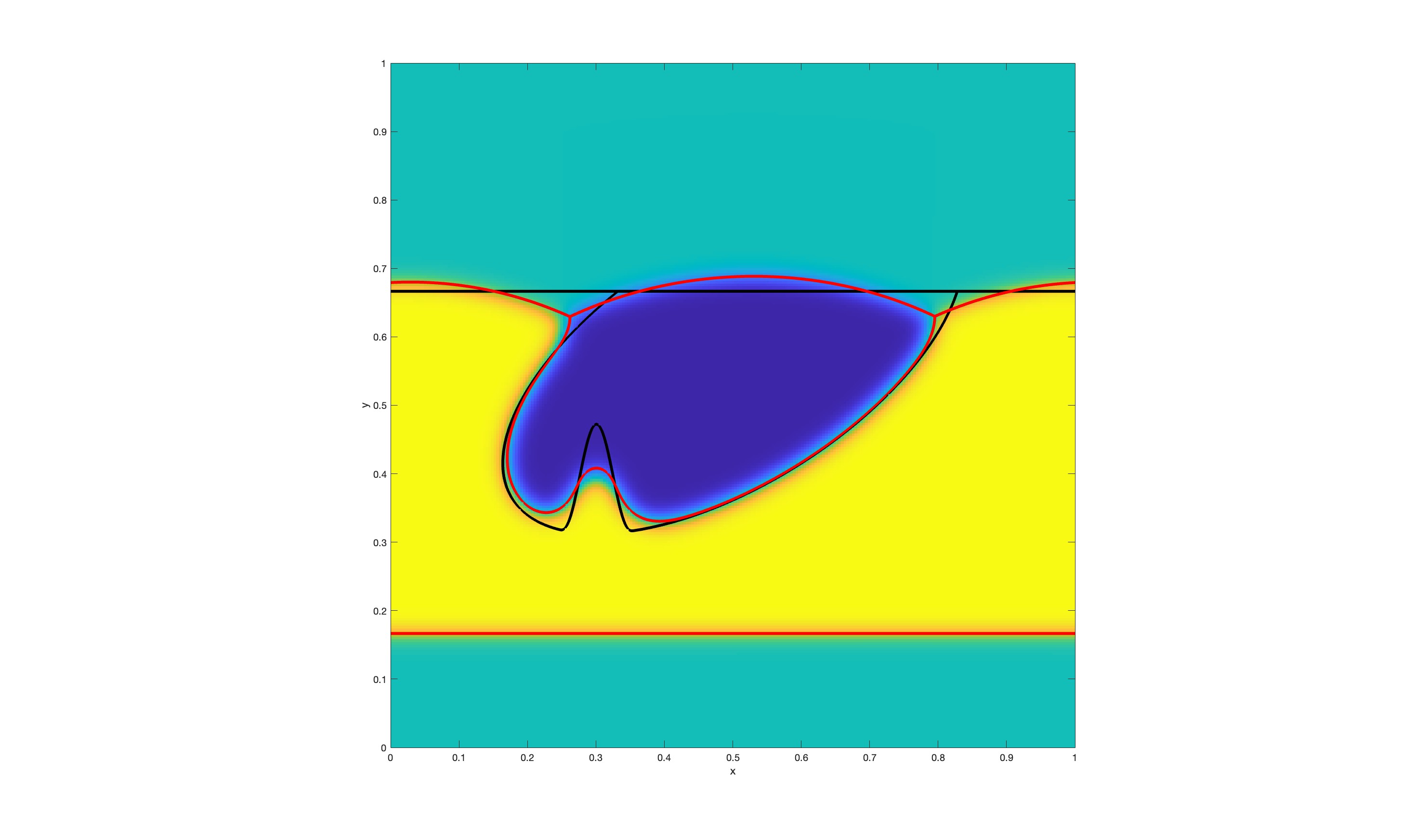}%
        \label{subfig:config3_256}%
    }\hfill
    \subfloat[$n=512$]{%
        \includegraphics[width=.30\linewidth,height=.20\textheight,
            keepaspectratio,trim=20cm 0cm 20cm 0cm,clip]{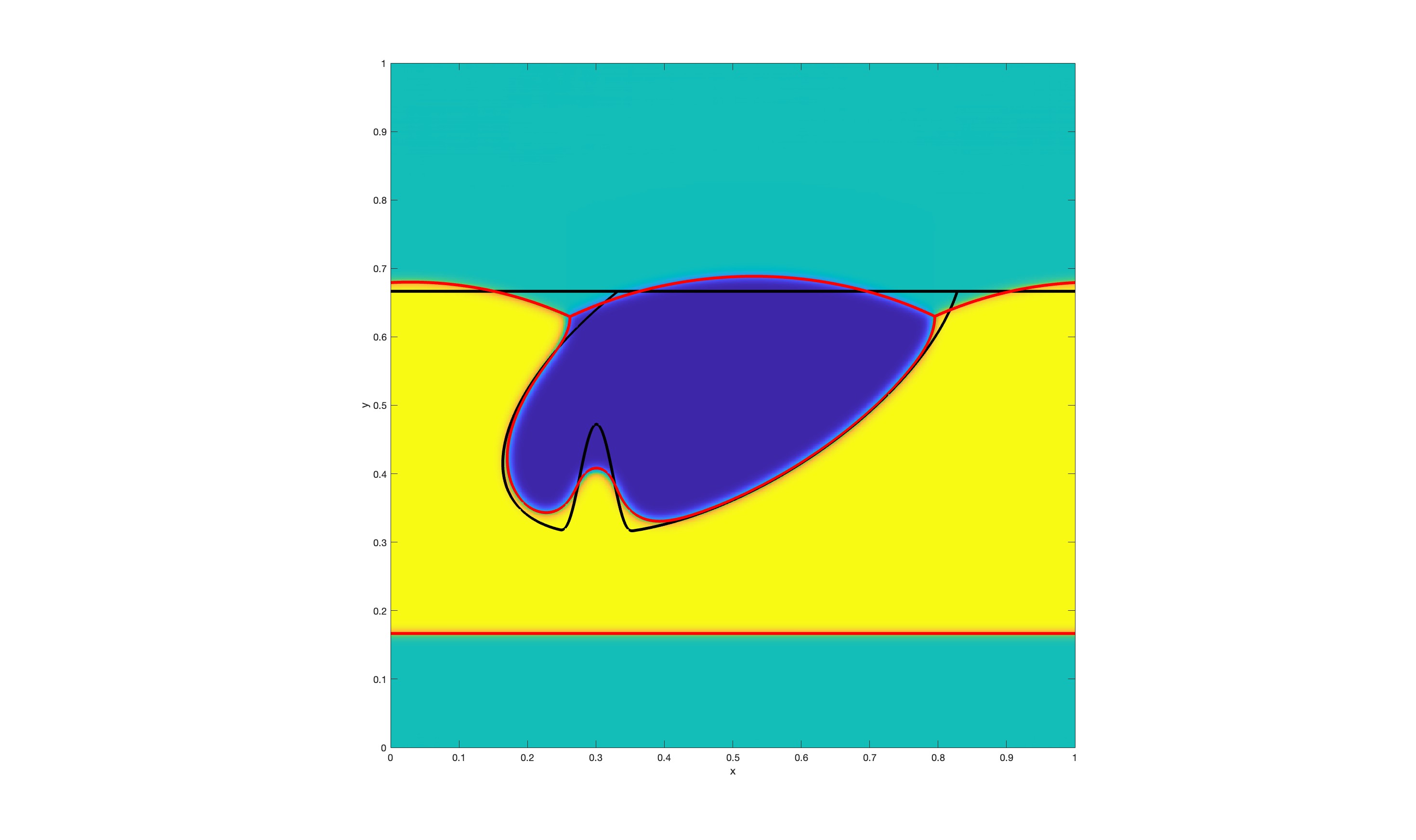}%
        \label{subfig:config3_512}%
    }\hfill
    \subfloat[$n=1024$]{%
        \includegraphics[width=.30\linewidth,height=.20\textheight,
            keepaspectratio,trim=20cm 0cm 20cm 0cm,clip]{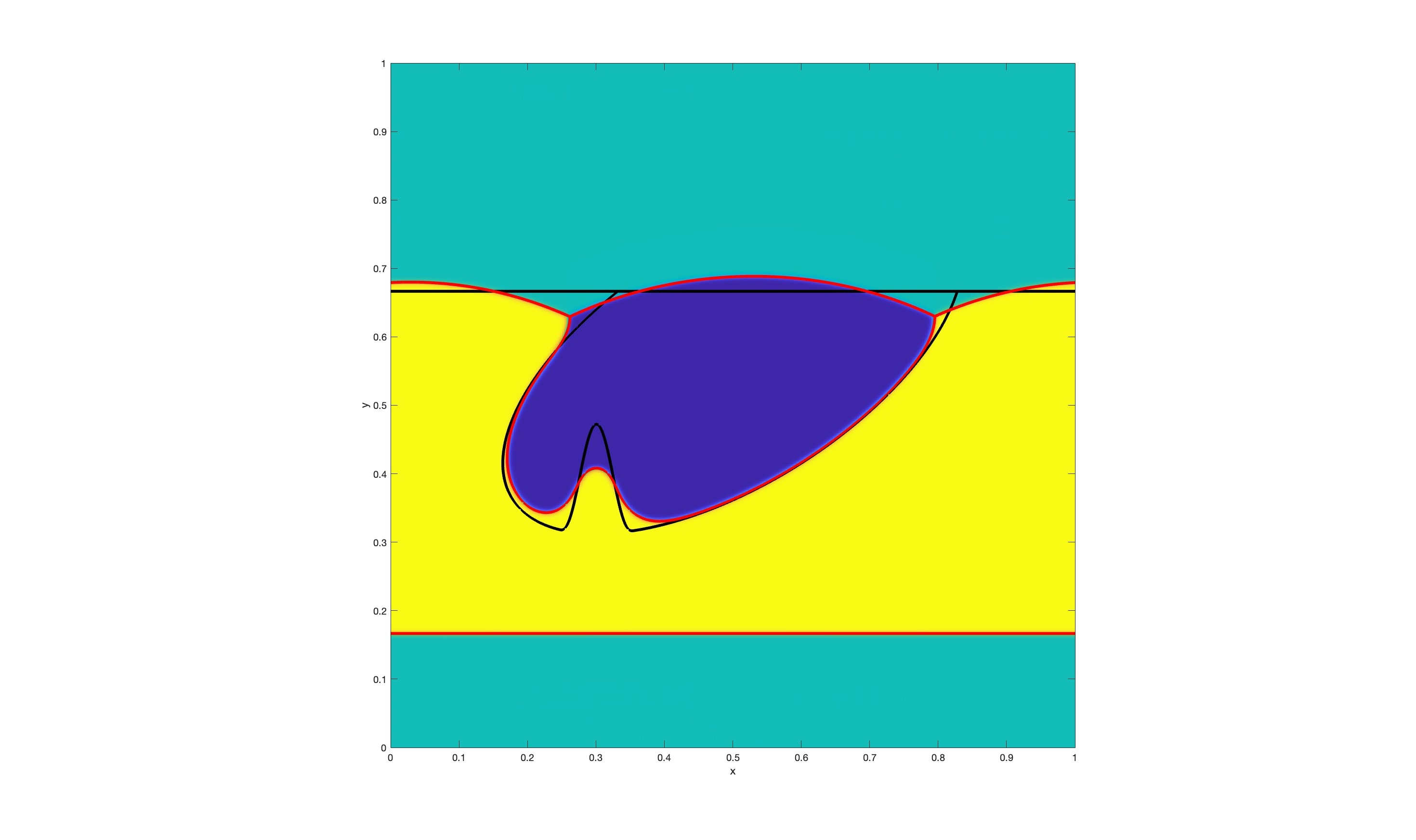}%
        \label{subfig:config3_1024}%
    }

    \par\vspace{6pt}

    \subfloat[$n=2048$]{%
        \includegraphics[width=.30\linewidth,height=.20\textheight,
            keepaspectratio,trim=20cm 0cm 20cm 0cm,clip]{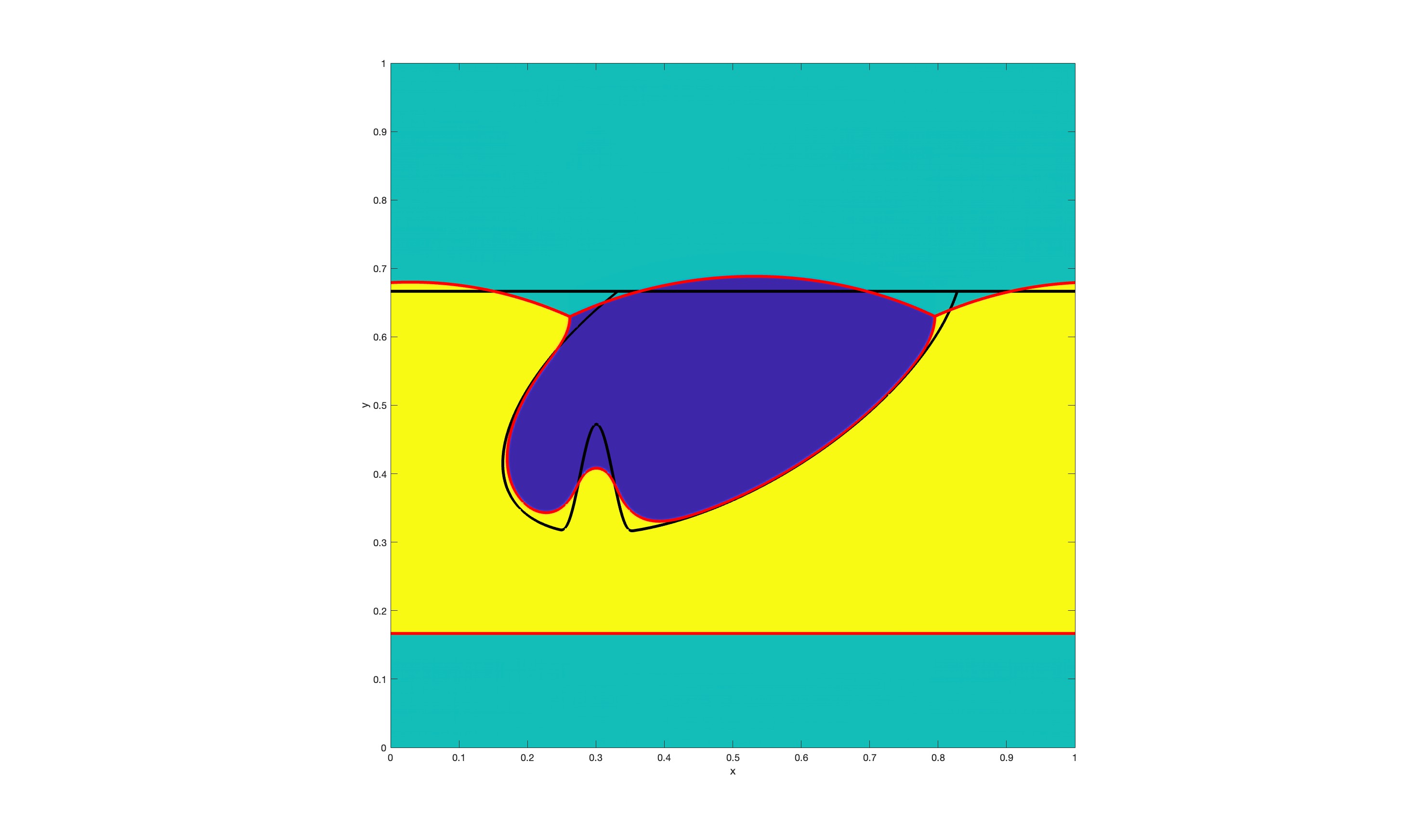}%
        \label{subfig:config3_2048}%
    }\hspace{.06\linewidth}
    \subfloat[Triple junction]{%
        \includegraphics[width=.30\linewidth,height=.20\textheight,
            keepaspectratio,trim=20cm 0cm 20cm 0cm,clip]{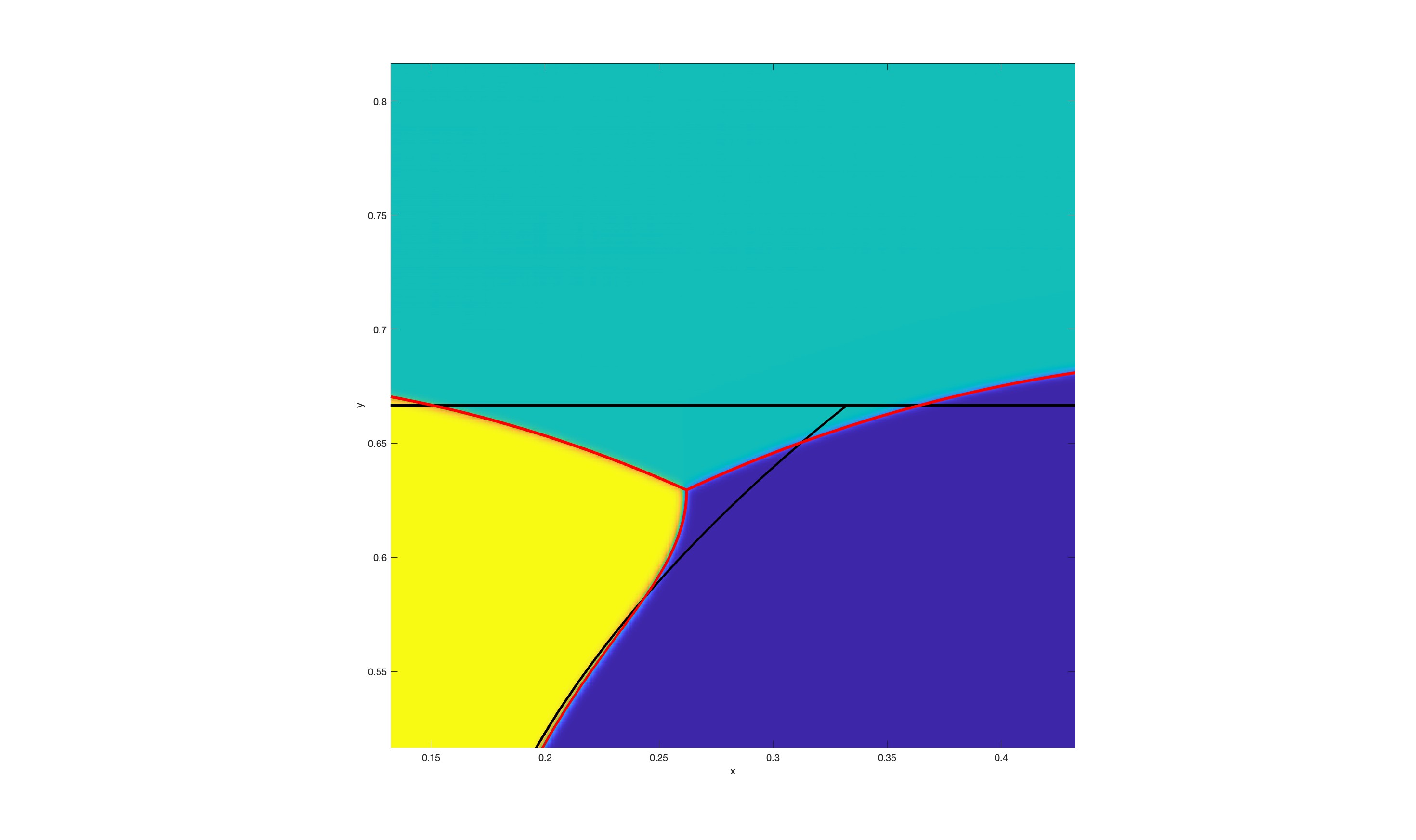}%
        \label{subfig:config3_zoom}%
    }

    \caption{(Experiment 3) Convergence study of an asymmetric configuration with two solid phases (blue and yellow) and a vapor phase (teal). Surface tension of the free surface $\sigma_{sv} = 1.2$. Final time $T = 8\times 10^{-4}.$}
    \label{fig:config3}

    \par\vspace{10pt}

    \begin{minipage}[c]{.56\linewidth}
        \centering
        \renewcommand{\arraystretch}{1.2}
        \setlength{\tabcolsep}{4pt}
        \resizebox{\linewidth}{!}{%
            \begin{tabular}{|l|l|l|l|l|}
                \hline
                $\delta x$ & $\varepsilon$ & $\delta t$ & Error & Order \\ \hline
                1/256  & 4/256  & $1.00\times10^{-4}$ & 0.0421 & -     \\ \hline
                1/512  & 4/512  & $2.42\times10^{-5}$ & 0.0212 & 0.990 \\ \hline
                1/1024 & 4/1024 & $6.11\times10^{-6}$ & 0.0106 & 1.000 \\ \hline
                1/2048 & 4/2048 & $1.53\times10^{-6}$ & 0.0053 & 1.000 \\ \hline
            \end{tabular}%
        }
        \captionof{table}{Table of errors for Experiment 3}
    \end{minipage}\hfill
    \begin{minipage}[c]{.40\linewidth}
        \centering
        \includegraphics[width=\linewidth,height=.22\textheight,keepaspectratio]{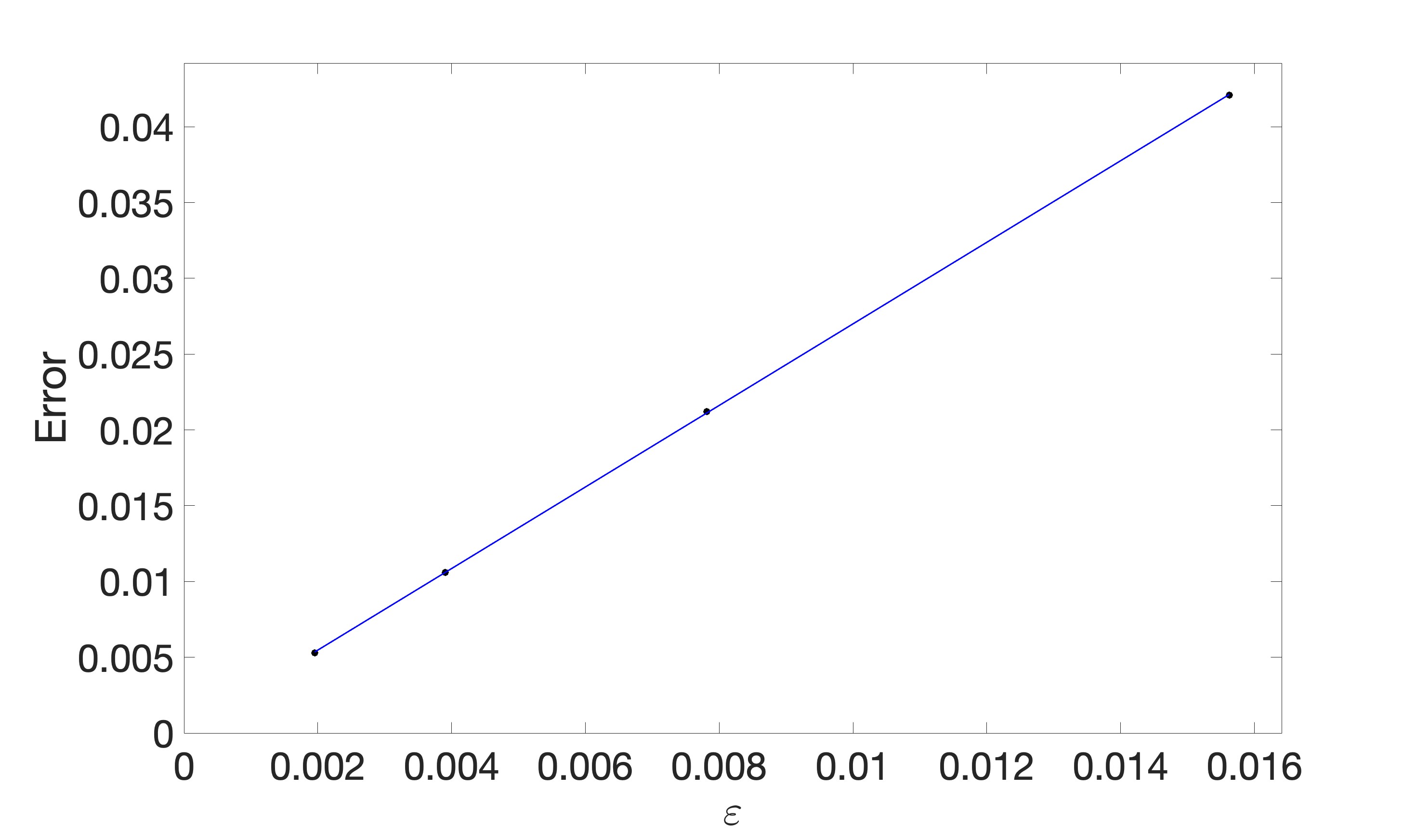}
        \captionof{figure}{Plot of error against $\eps$ for Experiment 3}
    \end{minipage}
\end{figure}

%% file: 6-extension.tex
\begin{figure}[h]
\begin{center}
\includegraphics[scale=0.5]{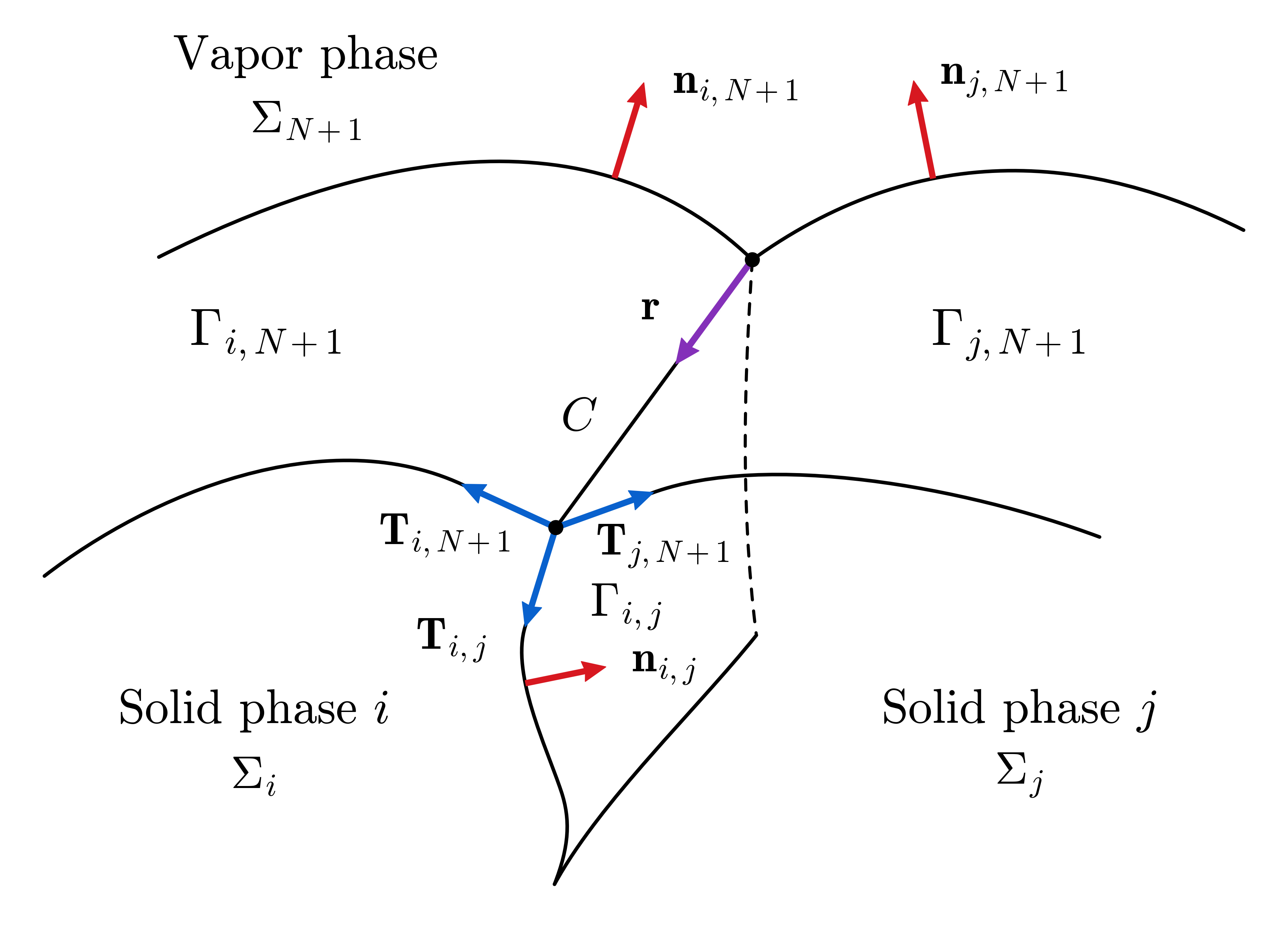}
\caption{A groove formed when the grain boundary $\Gamma_{i,j}$ between two solid phases meets the free surface $\Gamma_{i,N+1}\cup\Gamma_{j,N+1}$ along a curve $C$. The unit vector $\mathbf{r}$ is tangent to the curve. The unit vectors $\T_{k,l}$ are orthogonal to $\mathbf{r}$ and the unit normal vectors $\n_{k,l}$.}
\label{fig:groove3d}
\end{center}
\end{figure}

In 3D, the free surface and grain boundaries are now 2D surfaces. A groove is then formed when a grain boundary meets the free surface along a curve, as shown in Figure \ref{fig:groove3d}. The motion laws \eqref{eq:kss}-\eqref{eq:k} become
\begin{equation}\label{motion_3d}
    \begin{split}
        v_{i,N+1}(x,t) &= -\sigma_{sv}\Delta_{\Gamma_{i,N+1}(t)}H_{i,N+1}(x,t) \text{ for }x\in\Gamma_{i,N+1}(t), \; i=1,\ldots,N\\
        v_{i,j}(x,t) &= \sigma_{ss}H_{i,j}(x,t)\text{ for }x\in\Gamma_{i,j}(t), \; 1\leq i<j \leq N
    \end{split}
\end{equation}
and the boundary conditions \eqref{eq:herring}-\eqref{eq:flux} become
\begin{equation}\label{eq:bc_3d}
    \begin{cases}
        \sigma_{sv}\T_{i,N+1} + \sigma_{sv}\T_{j,N+1} + \sigma_{ss}\T_{i,j} = 0\\
        H_{i,N+1} = H_{j,N+1}\\
        \nabla_{\T_{i,N+1}}H_{i,N+1} + \nabla_{\T_{j,N+1}}H_{j,N+1} = 0
    \end{cases}
\end{equation}
along $C = C(t)$, for all $t\geq 0$. Here, $\Delta_\Gamma$ is the surface Laplacian operator of $\Gamma$ and $H_{k,l}(x,t)$ is the mean curvature at $x \in \Gamma_{k,l}(t)$, defined to be the sum of the principal curvatures of $\Gamma_{k,l}(t)$ at $x$.

Our new phase-field method \eqref{eq:pde} extends very naturally to the case with $N \geq 3$ solid phases in 3D, approximating the evolution \eqref{motion_3d}-\eqref{eq:bc_3d}. Let $\Omega = [0,1]^3$ be the periodic unit cube and $(\u(x,t),v(x,t)): \Omega \times [0,T] \to \R^{N-1} \times \R$ be vectorial order parameters that will describe the configuration of the phases in the domain. We first construct an $(N+1)-$well potential $W:\R^N \to \R$ with wells $\{\bfalpha_1,\ldots,\bfalpha_{N+1}\} \subset \R^{N}$ to accommodate $N$ solid phases and one vapor phase. Let $\{\c_1,\ldots,\c_N\}\subset\R^{N-1}$ be the vertices of a regular simplex satisfying
\begin{enumerate}[label=(\roman*)]
    \item $\c_i \cdot \c_j = \begin{cases}
        -\dfrac{3}{2N}, & i\neq j\\\\
        \dfrac{3}{2}\left(1-\dfrac{1}{N}\right), & i = j
    \end{cases}$
    \item $\displaystyle\sum_{i=1}^N \c_i = \mathbf{0}$
    \item $\lvert \c_i - \c_j \rvert^2 = 3$ if $i\neq j$
    \item $\displaystyle\sum_{i=1}^N \c_i \c_i^\top = \dfrac{3}{2}I_{N-1}$.
\end{enumerate}
Then, define the wells 
\begin{equation}
    \begin{cases}
        \bfalpha_i = (\c_i,0), & 1\leq i \leq N \quad \text{(representing solid phases)} \\
        \bfalpha_{N+1} = (\mathbf{0},1) & \quad \text{(representing vapor phase)}.
    \end{cases}
\end{equation}
Following the notation of Section \ref{sec:model}, define
\begin{equation}
    \varphi_i(\u,v) \coloneqq \begin{cases}
        \dfrac{1-v}{N} + \dfrac{2}{3}\c_i \cdot \u, & 1\leq i \leq N\\\\
        v, & i=N+1
    \end{cases}
\end{equation}
, which satisfy
\begin{enumerate}[label=(\roman*)]
    \item $\displaystyle\sum_{i=1}^{N+1}\varphi_i(\u,v) = 1$,
    \item $\varphi_i(\bfalpha_j) = \begin{cases}
        1, & i=j\\
        0, & i\neq j
    \end{cases}$
    \item $(\u,v) = \displaystyle\sum_{i=1}^{N+1} \varphi_i(\u,v)\bfalpha_i$.
\end{enumerate}

As before, let $\sigma_{sv}$ denote the surface tension of the free surface and introduce the constants
\begin{equation}
    \begin{cases}
        B_1 = \ldots = B_N = 3,\\
        B_{N+1} = 3(2\sigma_{sv} - 1),\\
        A_\u = 1,\\
        A_v = 3\sigma_{sv} - \dfrac{3(N-1)}{2N}.
    \end{cases}
\end{equation}
Define the $(N+1)-$well potential 
\begin{equation}
    W(\u,v) \coloneqq \sum_{i=1}^{N+1} B_i f(\varphi_i(\u,v)), \qquad f(s) = s^2(1-s)^2.
\end{equation}
Note that the case $N=2$ recovers precisely the method described in Section \ref{sec:model} (in 2D).

The following lemma establishes that the minimizing geodesic between each pair of wells is a straight line segment.

\begin{lemma}\label{lem:geodesics}
    Let $\sigma_{sv} > \frac{1}{2}$. For a curve $\bfgamma(s) = (\u(s),v(s)):\R \to \R^N$, define the energy
    \begin{equation}
        \Tilde{E}(\u,v) \coloneqq \int_\R \dfrac{A_\u}{2}|\u'(s)|^2 + \dfrac{A_v}{2}(v'(s))^2 + W(\u(s),v(s))\;ds.
    \end{equation}
    Then, for any $i\neq j$, the minimization problem
    \begin{equation}
        \min_{\bfgamma=(\u,v)}\left\{ \Tilde{E}(\u,v) \;:\; \bfgamma(-\infty) = \bfalpha_i,\; \bfgamma(+\infty) = \bfalpha_j \right\}
    \end{equation}
    has the unique solution (up to a translation in $s$) given by
    \begin{equation}\label{eq:geodesic}
        \bfgamma_{i,j}(s) = \left( 1-q(s) \right)\bfalpha_i + q(s)\bfalpha_j, 
    \end{equation}
    where
    \begin{equation}\label{eq:logistic}
        q(s) = \dfrac{1}{1+e^{-2s}}.
    \end{equation}
    Moreover, the induced surface tensions are
    \begin{equation}
        \sigma_{i,j} = \begin{cases}
             1, & i\neq j, \quad 1\leq i,j \leq N\\
            \sigma_{sv}, & i\neq j, \quad i=N+1 \text{ or }j=N+1.
        \end{cases}
    \end{equation}
\end{lemma}

\begin{proof}
    We first establish a lower bound on the energy $\Tilde{E}$ over all admissible curves. Let $\bfgamma(s) = (\u(s),v(s))$ be a curve satisfying $\bfgamma(-\infty) = \bfalpha_i$ and $\bfgamma(+\infty) = \bfalpha_j$. For $m = 1,\ldots,N+1$, define
    \begin{equation}
        \psi_m(s) \coloneqq \varphi_m(\u(s),v(s)).
    \end{equation}
    Expanding the squares and using properties (i)-(iv) of $\c_i$, we get
    \begin{equation}
        \dfrac{A_\u}{2}\lvert \u' \rvert^2 + \dfrac{A_v}{2}(v')^2 = \dfrac{1}{4}\sum_{m=1}^{N+1}B_m (\psi_m')^2
    \end{equation}
    and so the energy decomposes into a sum
    \begin{equation}
        \Tilde{E}(\u,v) = \sum_{m=1}^{N+1} B_m F(\psi_m),
    \end{equation}
    where
    \begin{equation}
        F(\psi) \coloneqq \int_\R \dfrac{1}{4}(\psi'(s))^2 + \psi(s)^2(1-\psi(s))^2 \; ds.
    \end{equation}
    By the Modica-Mortola trick, if $\psi(s)$ satisfies $\psi(-\infty) = 0$ and $\psi(+\infty) = 1$, then
    \begin{equation}\label{eq:mmtrick}
        F(\psi) \geq \int_\R |\psi'(s)||\psi(s)(1-\psi(s))|\;ds = \int_\R |g(\psi(s))'|\;ds \geq |g(1)-g(0)| = \dfrac{1}{6},
    \end{equation}
    where 
    \begin{equation}
        g(t) \coloneqq \int_0^t |s(1-s)|\;ds.
    \end{equation}
    Since $\bfgamma(s)$ connects $\bfalpha_i$ to $\bfalpha_j$, we have
    \begin{equation*}
        \begin{aligned}
            &\psi_i(-\infty) = 1,  &\psi_i(+\infty) = 0,\\
            &\psi_j(-\infty) = 0,  &\psi_j(+\infty) = 1,\\
            &\psi_k(-\infty) = 0,  &\psi_k(+\infty) = 0,
        \end{aligned}
    \end{equation*}
    for all $k\neq i,j$. Thus,
    \begin{equation}\label{eq:mmlowerbound}
        \Tilde{E}(\u,v) = \sum_{m=1}^{N+1} B_m F(\psi_m) \geq \dfrac{1}{6}(B_i + B_j),
    \end{equation}
    establishing the desired lower bound. 

    Next, we show that the candidate \eqref{eq:geodesic} and \eqref{eq:logistic} attains the lower bound. Observe that the proposed connection $\bfgamma_{i,j}$ (in the statement of the lemma) satisfies
    \begin{equation*}
    \begin{split}
        \psi_i(s) &= 1-q(s) \\
        \psi_j(s) &= q(s) \\
        \psi_k(s) &\equiv 0, \qquad \text{ for } k\neq i,j
    \end{split}
    \end{equation*}
    which are monotone functions satisfying the following ODEs:
    \begin{equation*}
    \begin{split}
        \psi_i' &= -2\psi_i(1-\psi_i) \\
        \psi_j' &= 2\psi_j(1-\psi_j).
    \end{split}
    \end{equation*}
    This means that $\psi_i,\psi_j$ saturate the inequalities in \eqref{eq:mmtrick} and thus $\bfgamma_{i,j}$ attains the lower bound \eqref{eq:mmlowerbound}.

    Next, we prove the uniqueness of the minimizing connection $\bfgamma_{i,j}$. Consider another curve $\overline{\bfgamma}_{i,j}(s) = (\overline{\u}(s),\overline{v}(s))$ connecting $\bfalpha_i$ to $\bfalpha_j$ that also attains the lower bound \eqref{eq:mmlowerbound}, i.e. $\Tilde{E}(\overline{\u}(s),\overline{v}(s)) = \dfrac{1}{6}(B_i + B_j)$. Setting $\zeta_m(s) = \varphi_m(\overline{\u}(s),\overline{v}(s))$ and using the lower bounds \eqref{eq:mmtrick} \& \eqref{eq:mmlowerbound}, we must have
    \begin{equation*}
        F(\zeta_i) = F(\zeta_j) = \dfrac{1}{6}, \qquad F(\zeta_k) = 0
    \end{equation*}
    for all $k\neq i,j$. In particular, 
    \begin{equation*}
        0 = F(\zeta_k) \geq \int_\R \dfrac{1}{4}(\zeta_k'(s))^2\;ds \implies \zeta_k \equiv \text{constant.}
    \end{equation*}
    Using the fact that $\zeta_k(-\infty) = \zeta_k(+\infty) = 0$, this means that $\zeta_k\equiv 0$. On the other hand, we have that $\zeta_i + \zeta_j + \cancelto{0}{\sum_{k\neq i,j}\zeta_k} = 1 \implies \zeta_i = 1 - \zeta_j$. Moreover, $\zeta_j$ must saturate the inequalities in \eqref{eq:mmtrick}, which means that it must satisfy the ODE
    \begin{equation*}
        \zeta_j'(s) = 2\zeta_j(s)(1-\zeta_j(s)), \qquad \zeta_j(-\infty) = 0, \; \zeta_j(+\infty) = 1.
    \end{equation*}
    Thus, up to a translation in $s$, 
    \begin{equation*}
        \zeta_j(s) = \dfrac{1}{1+e^{-2s}} = q(s).
    \end{equation*}

    Lastly, the surface tensions are given by the minimal connection costs
    \begin{equation}
        \sigma_{i,j} = \dfrac{1}{6}(B_i + B_j) = \begin{cases}
             1, & i\neq j, \quad 1\leq i,j \leq N\\
            \sigma_{sv}, & i\neq j, \quad i=N+1 \text{ or }j=N+1.
        \end{cases}
    \end{equation}
\end{proof}

Having established the optimal one-dimensional profiles between each pair of wells, the minimizing movement scheme \eqref{eq:minmov} can be adapted immediately to the current setting by defining 
\begin{equation}
    \bfPhi_n(\u,v) \coloneqq (1-v_n)(\u - \u_n) + \u_n(v-v_n).
\end{equation}
Indeed, along an interface between solid phase $i$ and vapor phase, $\u \approx (1-v)\c_i$. Thus, 
\begin{itemize}
    \item $\bfPhi_n \approx 0$ away from interfaces 
    \item $\bfPhi_n \approx 0$ near the free surface
    \item $\bfPhi_n \approx \u - \u_n$ near grain boundaries.
\end{itemize}
The minimizing movement scheme can then be written as
\begin{equation}\label{eq:minmov3D}
    (\u_{n+1},v_{n+1}) \in \argmin_{(\u,v)} \bigg\{ E_\eps (\u,v) + \frac{\eps}{2\delta t}\lVert v-v_n \rVert_{H_{\mu_n}^{-1}}^{2} + \frac{\eps}{2\delta t}\int_\Omega \lvert\bfPhi_n(\u,v)\rvert^2\;dx \;:\; \int_\Omega v\;dx =  \int_\Omega v_n\;dx\bigg\}
\end{equation}
whose (formal) limiting evolution as $\delta t \to 0$ is
\begin{equation}\label{eq:pde3D}
    \begin{cases}
        (1-v)\left( (1-v)\u_t + \u v_t \right) = \Delta \u - \dfrac{1}{\eps^2}\nabla_\u W(\u,v)\\\\
        v_t = -\nabla\cdot \bigg\{ \mu(v)\nabla \left( A_v \Delta v - \dfrac{1}{\eps^2}\dfrac{\partial W}{\partial v}(\u,v) - \u \cdot \left( (1-v)\u_t + \u v_t \right) \right) \bigg\}
    \end{cases}
\end{equation}

\subsection{3D simulations}

\begin{figure}[H]
    \centering
    \subcaptionbox{}{\includegraphics[width=0.39\textwidth]{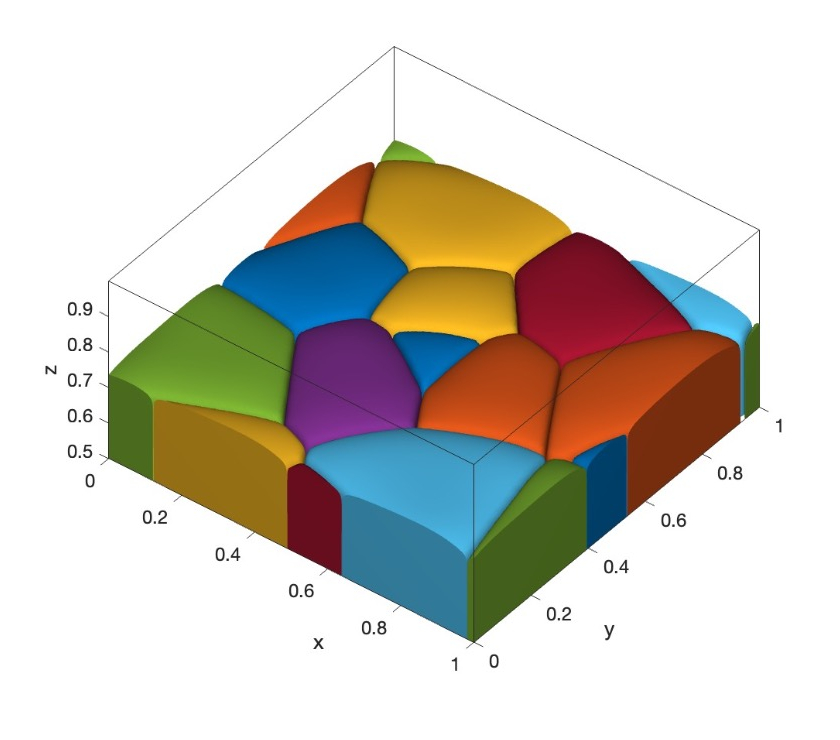}}
    \subcaptionbox{}{\includegraphics[width=0.39\textwidth]{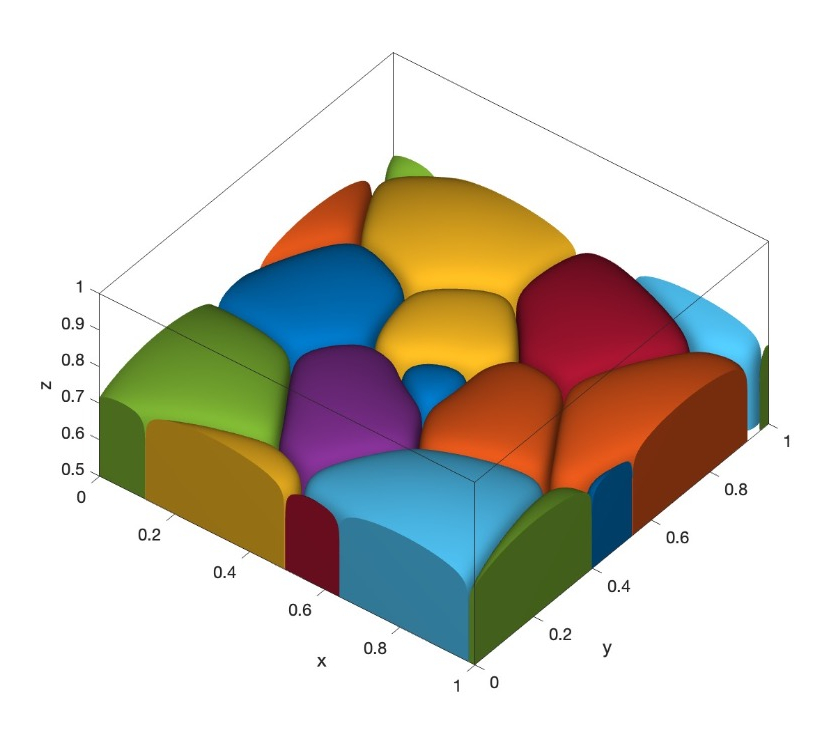}}\\
    \subcaptionbox{}{\includegraphics[width=0.39\textwidth]{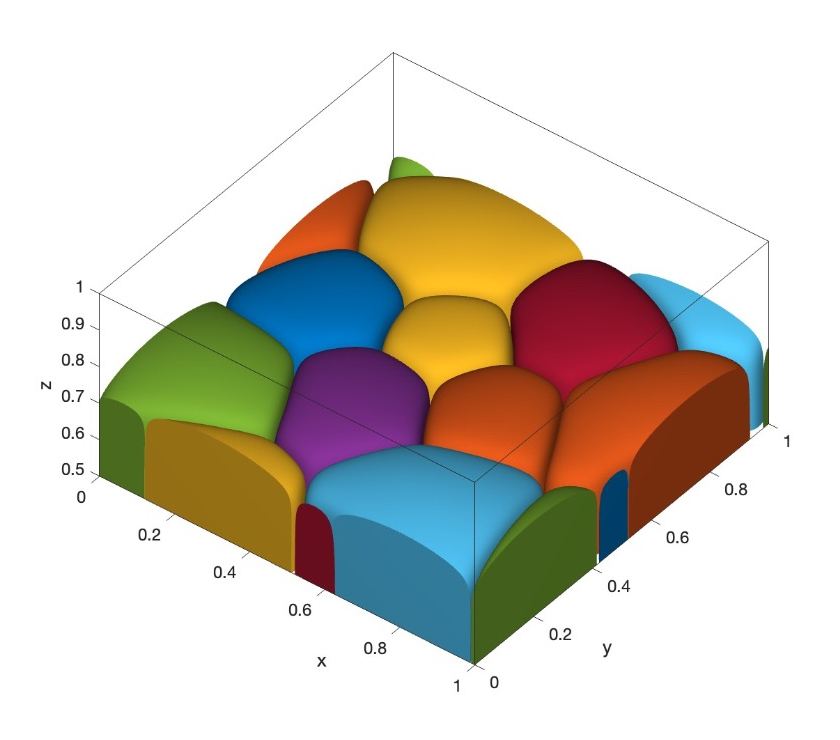}}
    \subcaptionbox{}{\includegraphics[width=0.39\textwidth]{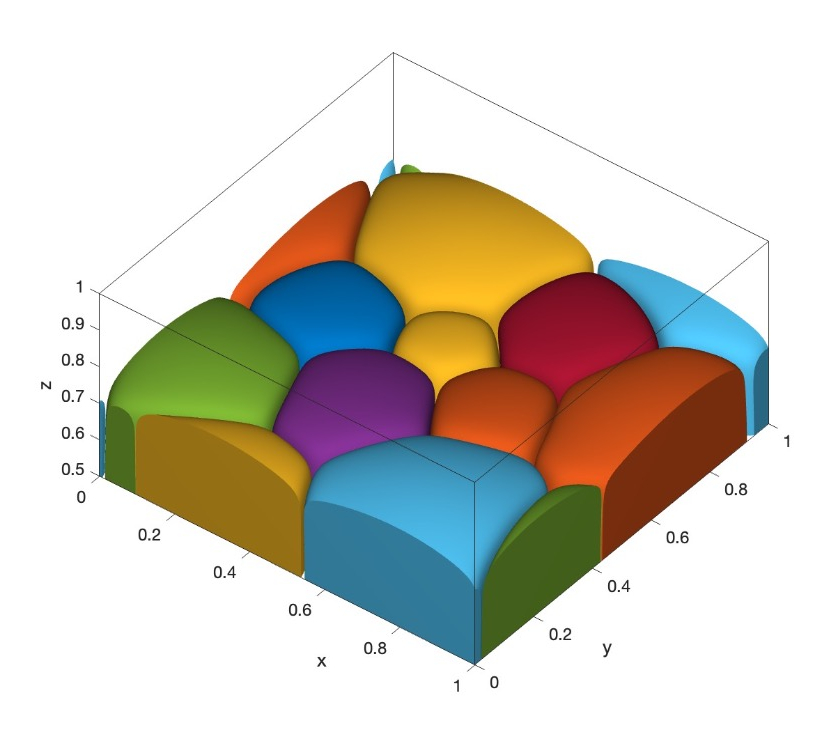}}
    \caption{\footnotesize 3D simulation of surface grooving in a thin polycrystalline film with $\sigma_{sv} = 1.5$, using the proposed phase-field method to approximate Mullins' model.}
    \label{fig:3Dgrains1}
\end{figure}

\begin{figure}[H]
    \centering
    \subcaptionbox{}{\includegraphics[width=0.4\textwidth]{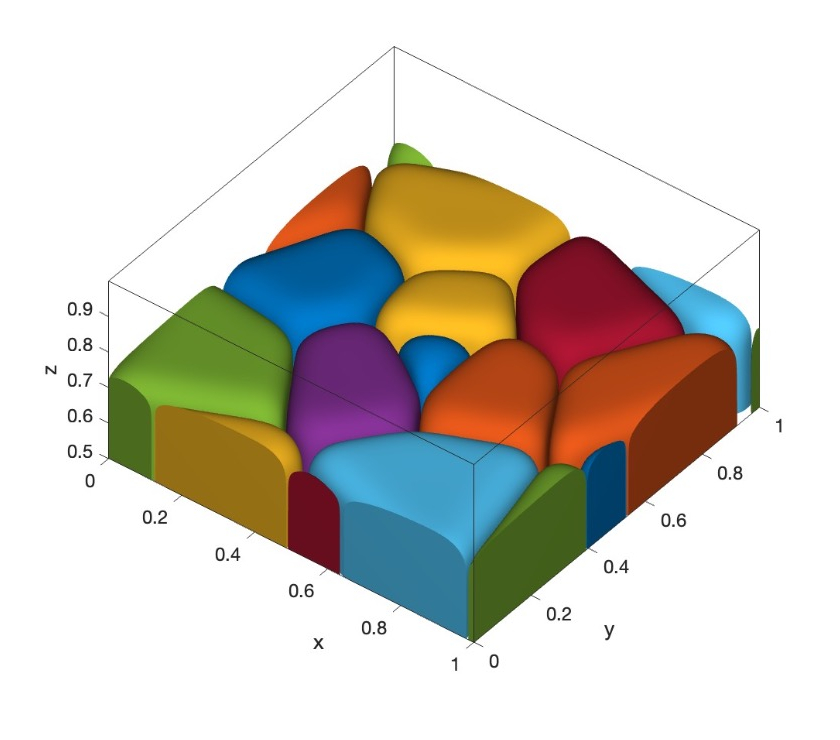}}
    \subcaptionbox{}{\includegraphics[width=0.4\textwidth]{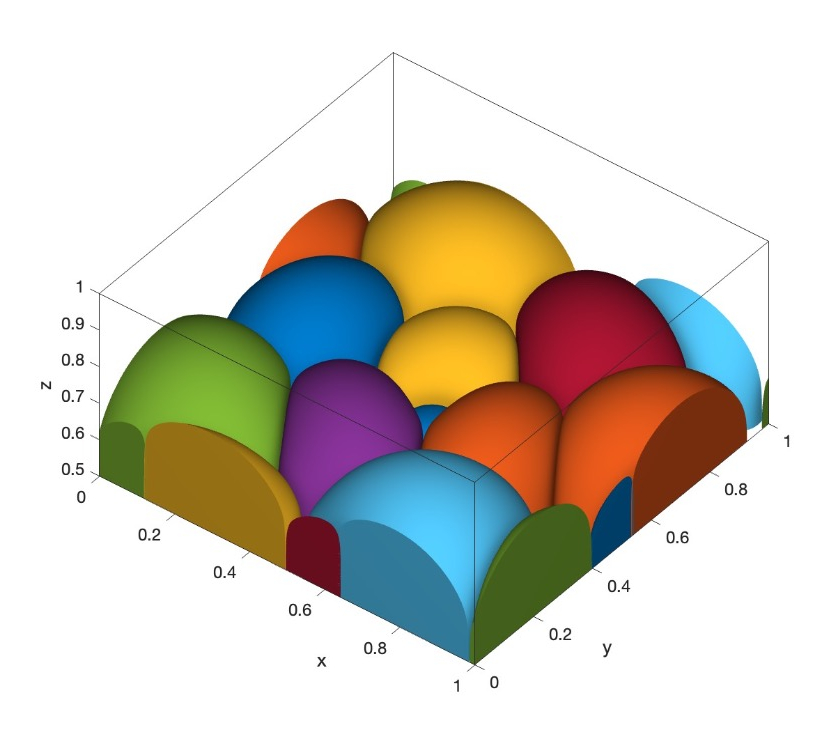}}\\
    \subcaptionbox{}{\includegraphics[width=0.4\textwidth]{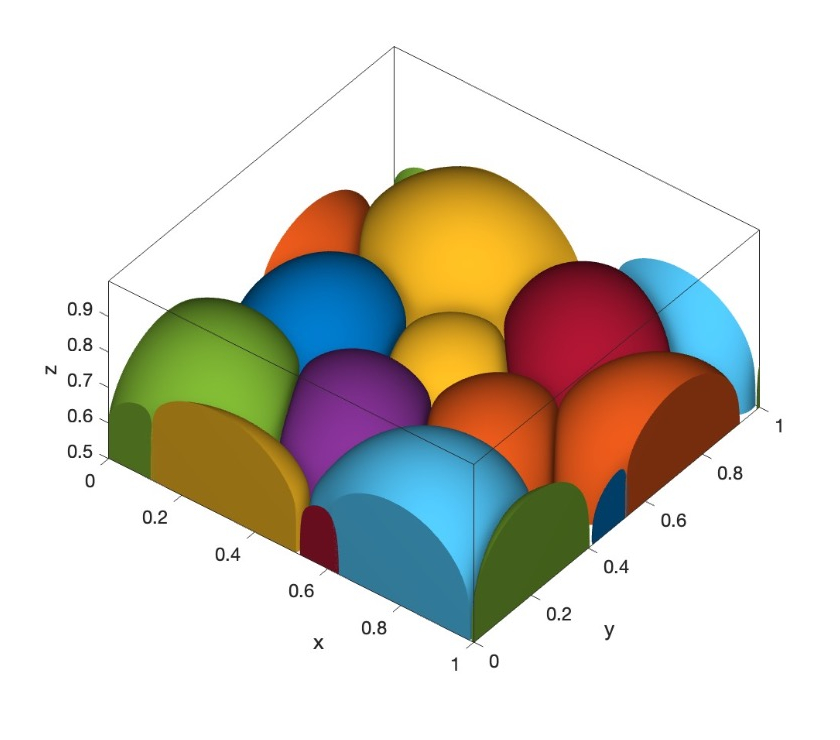}}
    \subcaptionbox{}{\includegraphics[width=0.4\textwidth]{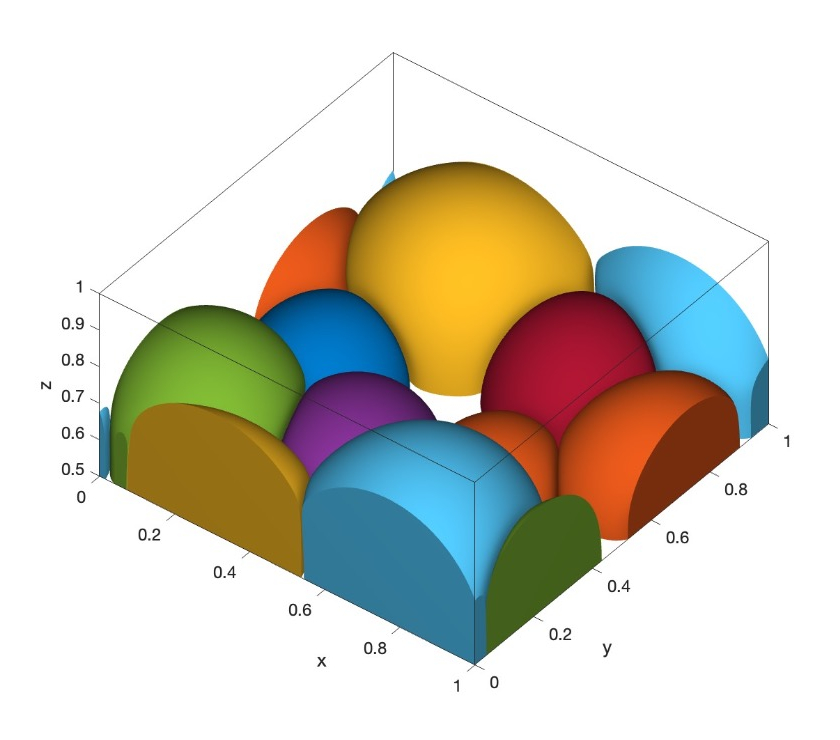}}
    \caption{\footnotesize 3D simulation of surface grooving in a thin polycrystalline film with $\sigma_{sv} = 0.6$, using the proposed phase-field method to approximate Mullins' model.}
    \label{fig:3Dgrains2}
\end{figure}

Figures \ref{fig:3Dgrains1} and \ref{fig:3Dgrains2} show 3D simulations on a $256\times 256\times 256$ spatial grid discretizing $[0,1]\times [0,1]\times [0,1]$ with periodic boundary conditions for two different choices of surface tension $\sigma_{sv}$.
(Only the top $256\times 256\times 128$ half of the domain is shown, as the film substrate is not modeled beyond simple vertical reflection of the grains about the $z=0.5$ plane).
The evolutions start with 10 columnar initial grains.
As might be expected, the higher surface tension $\sigma_{sv} = 1.5$ for the solid-vapor interface (Figure \ref{fig:3Dgrains1}) results in a less curved free surface, while the free surface with the lower surface tension $\sigma_{sv} = 0.6$ (Figure \ref{fig:3Dgrains2}) results in very highly curved solid-vapor boundaries.
It should be noted that the grains do {\em not} remain columnar.
In both simulations, the shrinking and disappearance of a grain can be seen (the blue solid grain near the center).
In the last image of Figure \ref{fig:3Dgrains2}, the film can be seen to ``rupture'': Disappearance of several grains ``exposes'' where there should be a substrate.
At that point, the model should be considered to be no longer physical; a better model (that is very feasible with an extension of our new phase-field method) would introduce solid-substrate and vapor-substrate surface tensions.

